\documentclass[11pt, leqno]{amsart} 
\usepackage{amssymb, amscd, amsfonts, amsbsy, amsmath, stmaryrd}
\usepackage{latexsym, exscale, mathrsfs, xcolor, esint, pifont}
\usepackage[colorlinks=true,linkcolor=blue,citecolor=red,urlcolor=red, 
]{hyperref}

\usepackage[utf8]{inputenc}

\calclayout

\usepackage{autobreak}
\allowdisplaybreaks

\makeatletter
\@namedef{subjclassname@2020}{%
  \textup{2020} Mathematics Subject Classification}
\makeatother

\theoremstyle{plain}
\newtheorem{theorem}[equation]{Theorem}
\newtheorem{lemma}[equation]{Lemma}
\newtheorem{corollary}[equation]{Corollary}
\newtheorem{proposition}[equation]{Proposition}

\theoremstyle{definition}

\newtheorem{remark}[equation]{Remark}

\numberwithin{equation}{section} 

\def\A{\mathcal{A}}

\def\B{\mathcal{B}}

\def\S{\mathbb{S}}

\def\K{\mathcal{K}}

\def\R{\mathbb{R}}
\def\Rn{\mathbb{R}^n}

\renewcommand{\Re}{\operatorname{Re}}
\newcommand{\pv}{\mathrm{p.v.}\, }
\newcommand{\1}{\mathbf1}

\newcommand{\supp}{\operatorname{supp}}

\newcommand{\norm}[1]{\lVert#1\rVert}

\begin{document}

\author{Mingming Cao}
\address{Mingming Cao\\
Institute for Advanced Study in Mathematics\\ 
Harbin Institute of Technology\\ 
Harbin 150001\\
People's Republic of China}
\email{mingming.cao@hit.edu.cn}

\author{Binyu Du}
\address{Binyu Du\\
Institute for Advanced Study in Mathematics\\ 
Harbin Institute of Technology\\ 
Harbin 150001\\
People's Republic of China} 
\email{bydu@stu.hit.edu.cn}

\thanks{The authors were supported by the National Natural Science Foundation of China (No. 12571101, 12526417, and 12671117).}

\year=2026 \month=12 \day=17

\date{\today}




\title{Sharp Smoothness in the Mateu--Orobitg--Verdera Problem}

\begin{abstract}
Let $T_{\Omega}^*$ denote the maximal truncation of a singular integral $T_{\Omega}$ with homogeneous kernel $K_{\Omega}(x) = |x|^{-n} \Omega(x/|x|)$, and let $M$ be the Hardy--Littlewood maximal operator. We determine the sharp $\mathscr{C}^m$ regularity threshold in Question 2 of Mateu, Orobitg and Verdera (Ann. of Math. (2) 174 (2011), 1429--1483). More precisely, for each positive integer $m$, we prove that the equivalence
\[
\|T_{\Omega}^*f\|_{L^2} \lesssim \|T_{\Omega}f\|_{L^2} \quad \iff \quad
T_{\Omega}^*f \lesssim M(T_{\Omega} f)
\]
holds for every real-valued even function $\Omega\in \mathscr{C}^m(\mathbb{S}^{n-1})$ of mean zero if and only if $n=2$ and $m \ge 2$. The planar proof requires only $H^2(\mathbb{S}^1)$ regularity of $\Omega$ and relies on the divisibility of its spherical harmonic components and cancellation among iterates of the Beurling transform. We also construct an explicit $\mathscr{C}^1(\mathbb{S}^1)$ counterexample for which the $L^2$ estimate holds but the pointwise bound fails. In higher dimensions, transverse harmonics of arbitrarily high degree allow us to construct such counterexamples at every finite order of smoothness. A uniform Mellin estimate ensures $L^2$ estimate, while a nonconstant transverse limit of the truncation multiplier quotient rules out pointwise domination.
\end{abstract}

\maketitle

\section{Introduction}\label{sec:introduction}

\subsection{Motivation}
Let $n \ge 2$ and $\Omega \in \mathscr{C}^{\infty}(\mathbb{S}^{n-1})$ be a real valued smooth function with the mean-zero property $\int_{\mathbb{S}^{n-1}} \Omega \, d\sigma = 0$. Given the homogeneous kernel $K_{\Omega}(x) := |x|^{-n} \Omega(x/|x|)$, the principal-value singular integral and its maximal truncation are defined by
\begin{align*}
T_{\Omega}f := \lim_{\varepsilon \to 0^+} T_{\Omega}^{\varepsilon} f
\quad \text{ and } \quad
T_{\Omega}^* f := \sup_{\varepsilon > 0} |T_{\Omega}^{\varepsilon} f|,
\end{align*}
where
\begin{align*}
T_{\Omega}^{\varepsilon} f(x)
:= \int_{|x-y| > \varepsilon} K_{\Omega}(x-y) f(y) \, dy.
\end{align*}
The relationship between $T_{\Omega}^*$ and $T_{\Omega}$ was established through the classical Cotlar's inequality 
\begin{align*}
T_{\Omega}^* f(x) \lesssim M(T_{\Omega}f)(x) + Mf(x), \quad x \in \Rn,
\end{align*} 
where $M$ denotes the Hardy--Littlewood maximal operator on $\mathbb{R}^n$. A foundational program, initiated by Mateu and Verdera \cite{MV} and developed in \cite{MOPV, MOV}, concerns when the term $Mf$ can be dropped so that
\begin{equation}\label{eq:intro-pointwise}
T_{\Omega}^* f(x) \le C_1 M(T_{\Omega}f)(x), \quad \text{ a.e. } x \in \Rn.
\end{equation} 
As discovered in \cite{MOPV, MV}, kernel parity plays a decisive role: odd operators such as first-order Riesz transforms fail to satisfy \eqref{eq:intro-pointwise} and require $M^2(T_{\Omega} f)$ instead of $M(T_{\Omega} f)$, while even higher-order Riesz transforms enjoy extra cancellation and permit \eqref{eq:intro-pointwise}.

The estimate \eqref{eq:intro-pointwise} immediately implies
\begin{equation}\label{eq:intro-relative}
\|T_{\Omega}^* f\|_{L^2} \le C_2 \|T_{\Omega}f\|_{L^2}, \quad \forall f \in L^2(\Rn).
\end{equation}
The converse, however, is considerably more delicate. In their significant work \cite{MOV}, Mateu, Orobitg, and Verdera proved that when $\Omega \in \mathscr{C}^{\infty}(\mathbb{S}^{n-1})$, the estimates \eqref{eq:intro-pointwise} and \eqref{eq:intro-relative} are equivalent, and hold if and only if $T_{\Omega}$ factors as $T_{\Omega} = R_P U$, where $R_P$ is a least-degree harmonic Riesz transform dividing every spherical harmonic component of $\Omega$ and $U$ is invertible in the algebra of smooth homogeneous Calderón--Zygmund multipliers. This result was extended to $L^p$ ($1<p<\infty$) and weak-$L^1$ estimates \cite{BCMO}, which resolved \cite[Question~1]{MOV}.

\cite[Question~2]{MOV} concerns the regularity of the kernel: 
\begin{align*}
& \emph{How far may the smoothness assumption on $\Omega$ be weakened?}
\\
& \emph{More concretely, does the equivalence between \eqref{eq:intro-pointwise} and \eqref{eq:intro-relative}}
\\
& \emph{still hold true for $\Omega \in \mathscr{C}^m(\mathbb{S}^{n-1})$ for some positive integer $m$?}
\end{align*}
In the proof of \cite{MOV}, the $\mathscr{C}^\infty(\mathbb{S}^{n-1})$ regularity plays two important roles: it ensures the convergence of certain series of truncation kernels whose norms grow polynomially with the harmonic degree, and it permits the inversion of a quotient multiplier in the algebra of smooth Calder\'{o}n--Zygmund operators. It is therefore natural to ask whether a sufficiently large but finite number of derivatives would suffice. A partial answer to this question was given by Bosch-Cam\'{o}s in her doctoral thesis \cite{BC}: the equivalence between \eqref{eq:intro-pointwise} and \eqref{eq:intro-relative} was established for $\Omega \in\mathscr{C}^{\alpha}(\mathbb{S}^1)$ with $\alpha > 46$ \cite[Theorem 2.6]{BC}; for $n \ge 3$, she obtained a finite smoothness condition depending on both the dimension and the degree of the first nonzero spherical harmonic in the expansion of \(\Omega\) \cite[Theorem 2.1]{BC}.

The dependence on the harmonic degree arises naturally in the polynomial division argument of \cite{MOV}. Indeed, writing $\Omega = \sum_{j=d}^{\infty} P_{2j}$, and $P_{2d} \not\equiv 0$, one needs to control the quotient polynomials \(Q_{2j-2d}\) defined by $P_{2j}= P_{2d} Q_{2j-2d}$. A key ingredient is an estimate of the form
\[
\|Q\|_{L^\infty(\mathbb S^{n-1})}
\leq C_P \, q^A
\|PQ\|_{L^\infty(\mathbb S^{n-1})},
\]
where \(q\geq1\) is the degree of \(Q\). Bosch-Cam\'{o}s showed that, in dimensions \(n\geq4\), the exponent \(A\) cannot, in general, be chosen independently of the degree of \(P\) \cite[Section 2.3]{BC}. This reveals a limitation of the polynomial division argument, but leaves open whether the dependence on the harmonic degree is intrinsic to the equivalence itself.

Thus, two questions have remained: (1) What is the least integer $m$ for which the equivalence holds in the plane? (2) In higher dimensions, can the smoothness assumption be made independent of the degree of the first nonzero spherical harmonic?

In this paper, we answer both questions. We show that two derivatives are optimal in the plane, while in every dimension $n \ge 3$, the equivalence can fail even for kernels of arbitrarily high finite regularity.

\subsection{Main results}
For each $n \ge 2$, let $m_{\mathrm{opt}}(n)$ be the least positive integer $m$ for which \eqref{eq:intro-pointwise} and \eqref{eq:intro-relative} are equivalent for every nonzero real-valued even function $\Omega \in \mathscr{C}^m(\mathbb{S}^{n-1})$ of mean zero. If no such integer exists, denote $m_{\mathrm{opt}}(n) = \infty$.

Our main result reveals a sharp distinction between the plane and higher dimensions

\medskip
\noindent\textbf{Main Theorem.} \emph{The optimal smoothness is given by}
\[
\quad m_{\mathrm{opt}}(2) = 2 
\quad \text{ and } \quad 
m_{\mathrm{opt}}(n) = \infty, \quad \forall n \ge 3.
\]

To explain Main Theorem in detail, let us introduce an algebraic condition. In the plane, write the Fourier expansion of an even mean-zero kernel $\Omega \in L^2(\mathbb{S}^1)$ in homogeneous harmonic polynomials as
\[
\Omega(\theta) = \sum_{k \ge 1} P_{2k}(\theta), \qquad P_{2k}(r,\theta) = r^{2k}(a_k \cos 2k\theta + c_k \sin 2k\theta).
\]
Under the Fourier convention $\widehat{f}(\xi) = \int_{\mathbb{R}^n} f(x) e^{-ix\cdot\xi}\,dx$, the harmonic multiplier formula \cite[Chapter~IV]{SteinWeiss} assigns to $P_{2k}$ the symbol
\begin{equation}\label{eq:normalization}
\gamma_{2k} P_{2k}(\xi/|\xi|), \qquad \gamma_{2k} = \frac{(-1)^k \pi}{k},
\end{equation}
so $\|m_{T_{\Omega}}\|_{L^{\infty}} \le C \sum_{k \ge 1} k^{-1}\|P_{2k}\|_{L^2} \le C \|\Omega\|_{L^2}$ and $T_{\Omega}$ is bounded on $L^2(\mathbb{R}^2)$. Let $d \ge 1$ be the first index with $P_{2d} \ne 0$. At finite regularity, we replace the smooth multiplier algebra of \cite{MOV} by the algebraic condition
\begin{equation*}\label{eq:algebra}
\tag{A}
P_{2d} \mid P_{2k} \quad \text{for every } k, \qquad \mu(\theta) = \sum_{k \ge d} \frac{\gamma_{2k}}{\gamma_{2d}}\frac{P_{2k}(\theta)}{P_{2d}(\theta)}, \qquad \inf_{\theta \in \mathbb{S}^1} |\mu(\theta)| > 0.
\end{equation*}
Each polynomial quotient $P_{2k}/P_{2d}$ extends unambiguously across the zero lines of $P_{2d}$. For $\Omega \in H^2(\mathbb{S}^1)$, condition \eqref{eq:algebra} means precisely that $T_{\Omega} = R_{2d} U$, where $R_{2d}$ is the harmonic Riesz transform of $P_{2d}$ and $U$ is invertible in the unital algebra of real, even $H^2(\mathbb{S}^1)$ angular multipliers.

In the plane, we prove the equivalence of \eqref{eq:intro-pointwise}, \eqref{eq:intro-relative}, and \eqref{eq:algebra} as follows.

\begin{theorem}\label{thm:c2}  
Let $\Omega \in H^2(\mathbb{S}^1)$ be a nonzero, real, even, mean-zero function. The following are equivalent:
\begin{list}{\rm (\theenumi)}{\usecounter{enumi}\leftmargin=1.3cm \labelwidth=1cm \itemsep=0.1cm \topsep=0.2cm \renewcommand{\theenumi}{\roman{enumi}}}

\item\label{list-point} $T_{\Omega}^* f(x) \le C_1 M(T_{\Omega}f)(x)$ a.e $x \in \Rn$; 

\item\label{list-L2} $\|T_{\Omega}^* f\|_{L^2} \le C_2 \|T_{\Omega}f\|_{L^2}$ for all $f \in L^2(\R^2)$; 

\item\label{list-alg} condition \eqref{eq:algebra} holds.
\end{list}
In particular, the equivalence holds for every $\Omega \in \mathscr{C}^2(\mathbb{S}^1)$.
\end{theorem}

As far as $\mathscr{C}^1(\mathbb{S}^1)$ regularity is concerned, Theorem \ref{thm:c2} fails as the following result shows. 

\begin{theorem}\label{thm:c1}
Let $\varepsilon = 1/100$ and
\begin{equation*}
\Omega(\theta) 
:= \sin(2\theta) + \varepsilon \sum_{\text{odd } k \ge 3} \frac{\sin(2k\theta)}{k^2(\log k)^2}.
\end{equation*}
Then $\Omega \in \mathscr{C}^1(\mathbb{S}^1)$ is real, even, and mean-zero, and satisfies \eqref{list-L2}--\eqref{list-alg}, but there is no constant $C_0 \in (0, \infty)$ such that $T_{\Omega}^* f(x) \le C_0 M(T_{\Omega} f)(x)$ a.e. $x \in \Rn$. 
\end{theorem}

In higher dimensions, the following provides counterexamples of arbitrarily high finite regularity. 
 
\begin{theorem}\label{thm:higher}
For every $n \ge 3$ and every integer $m \ge 0$, there exists a nonzero, real, even, mean-zero function $\Omega \in \mathscr{C}^m(\mathbb{S}^{n-1})$ such that
\begin{equation*}
\|T_{\Omega}^* f\|_{L^2(\mathbb{R}^n)} 
\le C_{n, m} \|T_{\Omega} f\|_{L^2(\mathbb{R}^n)}, \quad\forall f \in L^2(\mathbb{R}^n),
\end{equation*}
but there is no constant $C \in (0, \infty)$ such that
\begin{equation*}
T_{\Omega}^* f(x) \le C M(T_{\Omega}f)(x), \quad \text{a.e. } x \in \Rn, 
\end{equation*}
for every $f \in \mathcal{S}(\mathbb{R}^n)$.
\end{theorem}
\medskip

The Main Theorem is a direct consequence of Theorems \ref{thm:c2}, \ref{thm:c1}, and \ref{thm:higher}.

\subsection{The planar reductions}
\label{sec:planar-props}
The implication \eqref{list-point} \(\Longrightarrow\) \eqref{list-L2} follows from the maximal
theorem and approximation. For the converse we first recover
the common harmonic factor from the relative estimate.

\begin{proposition}
\label{prop:A}
Let \(\Omega\in H^1(\mathbb S^1)\). If \eqref{list-L2} holds, then 
\begin{align*}
P_{2d}\mid P_{2k} \, \text{ for every } k, 
\quad 
\mu \in H^1(\S^1),
\quad \text{ and } \quad 
\inf_{\theta \in \S} |\mu(\theta)| > 0.
\end{align*}
\end{proposition}

The next step is to express all truncations through a single kernel.
The exponent \(5/2\) gives an integrable radial majorant in the plane.

\begin{proposition}\label{prop:B}
Suppose that \(\Omega\in H^2(\mathbb S^1)\) and \eqref{eq:algebra} holds.
Then there exists \(\gamma\in L^2(\R^2)\cap L^\infty(\R^2)\) such that
\begin{equation*}
|\gamma(x)|\le C(1+|x|)^{-5/2}
\quad \text{ and } \quad
T_{\Omega}^t f = \gamma_t*(T_{\Omega} f),
\end{equation*}
where $\gamma_t(x) = t^{-2} \gamma(x/t)$.
\end{proposition}

For the \(\mathscr{C}^1\) example, the same factorization holds, but the decay along one ray is too slow for pointwise domination.

\begin{proposition}\label{prop:C}
Given $\Omega$ as in Theorem \ref{thm:c1}, there exists \(\gamma\in L^2(\R^2) \cap L^{\infty}(\R^2)\) such that
\begin{equation}\label{eq:main-tail}
\widehat{\gamma} \in L^{\infty}(\R^2), \quad
T_{\Omega}^t f = \gamma_t*(T_{\Omega} f), \quad \text{and} \quad
\lim_{r\to\infty}r^2\log r\,\gamma(r, 0)
= \frac{\varepsilon}{4\pi\mu(0)}.
\end{equation}
\end{proposition}

Theorem \ref{thm:c2} will follow from Propositions \ref{prop:A}--\ref{prop:B}, and Proposition \ref{prop:C} is the core of the proof of Theorem \ref{thm:c1}.

\subsection{The higher-dimensional reductions}\label{sec:higher-props}
Let \(n \ge 3\), \(m \ge 0\), \(0<\alpha<1\), and \(D \ge m+n+4\) be an even integer. Simply write \(d=n-1\) and \(\xi=(\xi',\xi_n)\in\R^d\times\R\).

We construct the example by prescribing its multiplier.

\begin{proposition}
\label{prop:D}
The degree-zero function, set equal to zero when \(\xi'=0\),
\[
 m_{n,D,\alpha}(\xi)
 =P_D(\xi')|\xi'|^{-\alpha}|\xi|^{\alpha-D},
 \qquad P_D(\xi')=\Re[(\xi_1+i\xi_2)^D],
\]
is the multiplier of the real, even, mean-zero function 
\(\Omega_{n,D,\alpha}\) in \eqref{hn-explicit-Omega}.
This kernel belongs to \(\mathscr{C}^m(\mathbb S^{n-1})\).
\end{proposition}

Let \(T\) be the operator of Proposition~\ref{prop:D}.
A high longitudinal frequency isolates a multiplier acting only on
the transverse variables. Let \(A(t|D'|)\) denote the operator with
symbol \(A(t|\xi'|)\).

\begin{proposition}\label{prop:E}
There is a bounded Borel function \(a\) such that \(m_{T_{\Omega}^1}=a\,m_{T_{\Omega}}\)
almost everywhere. It depends only on \((|\xi'|,|\xi_n|)\), is
continuous along each ray, and equals one on the polar axis.
For every \(\eta\in\R^d\),
\[
 \lim_{R\to\infty}a(\eta,R)=A(|\eta|),\qquad
 A(t)=
 \frac{\displaystyle\int_t^\infty
 v^{\alpha-D-d/2}J_{D+d/2-1}(v)\,dv}
 {\displaystyle 2^{\alpha-D-d/2}
 \Gamma(\alpha/2)/\Gamma(D+d/2-\alpha/2)}.
\]
The profile is continuous, \(A(0)=1\), and for some \(c>0\),
\[
 A(t)=1 - c t^\alpha + O(t^{\alpha+2}), \qquad t \to 0^+.
\]
Its inverse Fourier transform \(k_A=\mathcal F_{\R^d}^{-1}[A(|\,\cdot\,|)]\)
and its maximal dilations satisfy
\[
 |k_A(x')|\le C(1+|x'|)^{-d-\alpha},\qquad
 \left\|\sup_{t>0}|A(t|D'|)g|\right\|_{L^2(\R^n)}
 \le C\|g\|_2 .
\]
\end{proposition}

The nonconstant limit will contradict pointwise domination. To prove
relative \(L^2\) control, we estimate the difference between the quotient
and this limit on every ray. In polar notation we write
\(a(\rho,\cos\delta)=a(\rho\sin\delta\,\omega,\rho\cos\delta)\)
for \(\rho>0\), \(\omega\in\mathbb S^{d-1}\).

\begin{proposition}\label{prop:F}
For the representative in Proposition~\ref{prop:E}, set
\[
 r_\delta(\rho)
 =a(\rho,\cos\delta)-A(\rho\sin\delta),\qquad
 \mathcal D=\rho\partial_\rho.
\]
Each \(r_\delta\) is locally absolutely continuous on \((0,\infty)\), and
\[
 \sup_{0<\delta\le\pi/2}
 \int_0^\infty\bigl(|r_\delta(\rho)|^2+
                  |\mathcal D r_\delta(\rho)|^2\bigr)
 \frac{d\rho}{\rho}<\infty.
\]
More precisely, for \(0<\delta\le\pi/2\) and \(\sigma\in\R\),
\[
 \left|\int_0^\infty \mathcal D r_\delta(\rho)\,
         \rho^{i\sigma}\frac{d\rho}{\rho}\right|
 \le C_{n,D,\alpha}
 \frac{|\sigma|}{(1+|\sigma|)^{1+d/2}}.
\]
\end{proposition}

We will deduce Theorem \ref{thm:higher} from Propositions \ref{prop:D}--\ref{prop:F}.

\subsection{The role of the dimension}
\label{essential-dimensional-difference}
In the plane the zero lines of a single harmonic constrain all the
others. If \(P_{2d}\) is the first nonzero harmonic and divides
\(P_{2k}\ne0\), then \(k=dN\) and, after rotation, their angular parts
are multiples of \(\sin u\) and \(\sin Nu\), where \(u=2d\theta\).
The identity
\[
 \frac{\sin(Nu)}{\sin u}
 =\sum_{h=0}^{N-1}e^{i(N-1-2h)u},\qquad
 \left|\frac{\gamma_{2k}}{\gamma_{2d}}\right|=\frac1N
\]
turns the normalized quotient into an average of \(N\) modes up to a
constant. Let \(S_k\) denote the operator of this quotient and \(b_k\)
the radial correction in \eqref{eq:block-bk}. Keeping those modes
together gives, by Proposition~\ref{prop:block-normalized},
\begin{equation}\label{intro-block-gain}
 \|w(D)S_kb_k\|_\infty\le C_{P_{2d}}k\|P_{2k}\|_2
 \sum_{j\in\mathbb Z}(1+|j|)|w_j|,
 \qquad w(\theta)=\sum_j w_je^{2ij\theta}.
\end{equation}
This is the gain needed in Proposition~\ref{prop:B}:
\(\Omega\in H^2\) gives \(\sum k\|P_{2k}\|_2<\infty\), while
Proposition~\ref{prop:A} gives \(w=\mu^{-1}\in H^2\) under
\eqref{eq:algebra}, so the weighted sum is finite. A compactly
supported distribution of mass zero and the half-H\"older regularity
of the angular kernel of \(w\) then give the decay $|\gamma(x)|\le C(1+|x|)^{-5/2}$. 
 
In Proposition~\ref{prop:C} the harmonic division is just as rigid.
What changes is the modulus of continuity of the inverse angular
kernel. Its logarithmic cusp satisfies
\[
 \omega_{\mu^{-1}}(t)-\omega_{\mu^{-1}}(0)
 \sim\frac{\varepsilon}{4\pi\mu(0)^2\log(1/|t|)}.
\]
Transverse projection, including the atom at the origin in
\eqref{opt:projection-formula}, converts this cusp into
\eqref{eq:main-tail}. The resulting correction is integrable
(Remark~\ref{rem:angular-integrability}), but the series
\(\sum_j4^j|\gamma(2^je_1)|\) diverges. Lemma~\ref{opt:annular-test}
shows why this distinction matters.

For \(n\ge3\) the obstruction is different. The transverse space
\(\R^{n-1}\) admits nonzero harmonic polynomials \(P_D\) of arbitrarily
high degree. Near a pole, the symbol in Proposition~\ref{prop:D} is
\(P_D(y)|y|^{-\alpha}\), homogeneous of degree \(D-\alpha\).
Increasing \(D\) compensates for the loss of \(n/2\) Sobolev
derivatives in reconstructing the kernel. Yet the factor
\(|y|^{-\alpha}\) still produces the nonconstant transverse profile
in Proposition~\ref{prop:E}. The profile and the remainder in
Proposition~\ref{prop:F} each give an \(L^2\) maximal bound, but
the profile acts on slices and can be detected by functions supported
predominantly in a thin slab. Isotropic ball averages of these functions
can be made arbitrarily small at the test point.
In the plane the transverse equation \(P''=0\) forbids the very first
step of this construction.

The rest of the paper is organized as follows. 
Section~\ref{sec:reduction} deduces Theorems~\ref{thm:c2}, \ref{thm:c1}, and~\ref{thm:higher}
from Propositions \ref{prop:A}--\ref{prop:F}. 
Sections~\ref{sec:proof-A} and~\ref{sec:proof-B} establish the
algebraic necessity and the normalized block estimate used in
Theorem~\ref{thm:c2}.
Section~\ref{sec:proof-C} proves the inverse cusp and ray-tail
asymptotics for Theorem~\ref{thm:c1}.
Sections~\ref{sec:proof-D}, \ref{sec:proof-E}, and~\ref{sec:proof-F}
establish the spherical reconstruction, transverse Bessel limit,
and uniform conformal--Mellin estimate, respectively, for
Theorem~\ref{thm:higher}.

\section{Proofs of the main theorems}\label{sec:reduction}
We first prove the planar equivalence, then give the annular test that
detects its failure at the endpoint. The higher-dimensional argument is
independent of both planar proofs.

\subsection{Proof of Theorem~\ref{thm:c2}}
If condition \(\eqref{list-point}\) holds, the maximal theorem \cite[Chapter~I]{Stein} gives, for Schwartz functions,
\[
 \|T_{\Omega}^*f\|_{L^2} 
 \le C\|M(T_{\Omega} f)\|_{L^2}
 \le C\|M\|_{L^2\to L^2}\|T_{\Omega} f\|_{L^2}.
\]
Here is a precise extension to \(L^2\), also used below.
Polar coordinates give
\begin{equation}\label{eq:kernel-exact-L2}
 \|K\1_{\{|x|>t\}}\|_{L^2}^2
 =\|\Omega\|_{L^2(\mathbb S^1)}^2\int_t^\infty r^{-3}\,dr
 =\frac{\|\Omega\|_{L^2(\mathbb S^1)}^2}{2t^2}.
\end{equation}
Thus for Schwartz \(f_j\to f\) in \(L^2\),
\[
 \|T_{\Omega}^t(f_j-f)\|_{L^\infty}
 \le \frac{\|\Omega\|_{L^2(\mathbb S^1)}}{\sqrt2\,t}\|f_j-f\|_{L^2}\longrightarrow0.
\]
Also, for \(0<s<t\),
\[
 \|K\1_{\{|x|>s\}}-K\1_{\{|x|>t\}}\|_{L^2}^2
 = \|\Omega\|_{L^2(\mathbb S^1)}^2 (s^{-2}-t^{-2})/2,
\]
so \(t\mapsto T_{\Omega}^t f(x)\) is continuous. The supremum can be taken over
positive rational \(t\); in particular it is measurable, and
\(T_{\Omega}^*f \le \liminf_j T_{\Omega}^*f_j\). Fatou's lemma gives condition \(\eqref{list-L2}\).

Proposition~\ref{prop:A} proves \(\eqref{list-L2}\Rightarrow\eqref{list-alg}\).
For the remaining implication use Proposition~\ref{prop:B} and write
\(g = T_{\Omega} f\). Its decay bound gives, at every point where \(Mg(x)<\infty\),
\begin{align}\label{eq:explicit-dyadic-maximal}
 |\gamma_t*g(x)|
 &\le Ct^{-2}\int_{|y|<t}|g(x-y)|\,dy
 \\ \notag
 &\quad+C\sum_{j\ge0}t^{-2}2^{-5j/2}
       \int_{|y|<2^{j+1}t}|g(x-y)|\,dy
       \\ \notag
 &\le C\pi \bigg(1+4\sum_{j\ge0}2^{-j/2} \bigg)Mg(x).
\end{align}
The right side is independent of \(t\), proving \(\eqref{list-alg}
\Rightarrow\eqref{list-point}\). Hence all three conditions are equivalent.

\subsection{Proof of Theorem~\ref{thm:c1}}

The first lemma removes the restriction that the function on the
right of the maximal estimate have the form \(T_{\Omega} f\). This is needed
because the multiplier of the example vanishes on the coordinate axes.

\begin{lemma}\label{opt:range-density}
Suppose \(m_{T_{\Omega}}(\xi)=-2\pi\mu(\xi)\xi_1\xi_2/|\xi|^2\), with
\(\mu\) bounded and bounded away from zero, and suppose the quotient
kernel \(\gamma\in L^2(\mathbb R^2)\) satisfies \(T_{\Omega}^1 f=\gamma*T_{\Omega} f\).
If \(|T_{\Omega}^1f|\le C M(T_{\Omega} f)\) almost everywhere for every \(f\in L^2\), then
\[
 |(\gamma*g)(0)|\le C Mg(0)
 \quad\hbox{for every }g\in \mathscr{C}_c^\infty(\mathbb R^2).
\]
\end{lemma}
\begin{proof}
Choose \(\chi\in \mathscr{C}_c^\infty(\mathbb R)\), equal to one near zero,
and let \(P_{\delta,j}\) be the multiplier
\(\chi(\xi_j/\delta)\). For fixed \(g\in \mathscr{C}_c^\infty\), set
\[
 g_\delta=(I-P_{\delta,1})(I-P_{\delta,2})g.
\]
Then \(g_\delta\) is Schwartz and its Fourier transform vanishes
in strips around both coordinate axes. Choose \(\chi=1\) on \([-b,b]\), where \(b>0\).
On the support of \(\widehat g_\delta\), both
\(|\xi_1|\) and \(|\xi_2|\) are at least \(b\delta\), so
\[
 |m_{T_{\Omega}}(\xi)|^{-1}
 =\frac{|\xi|^2}{2\pi|\mu(\xi)||\xi_1\xi_2|}
 \le\frac{|\xi|^2}{2\pi(\inf|\mu|)b^2\delta^2}.
\]
Since \(\widehat g_\delta\) is Schwartz,
\(\widehat f_\delta=\widehat g_\delta/m_{T_{\Omega}}\) belongs to \(L^2\), and
\(T_{\Omega} f_\delta=g_\delta\). No smoothness of \(f_\delta\) is asserted or needed.

Dominated convergence gives \(g_\delta\to g\) in \(L^2\).
If \(p\) is the inverse Fourier transform of \(\chi\), then
\[
 |P_{\delta,1}g(x_1,x_2)|
 \le C\delta\sup_{x_2}\int_{\mathbb R}|g(u,x_2)|\,du,
\]
and similarly for \(P_{\delta,2}\); the double projection has
supremum norm at most \(C\delta^2\|g\|_{L^1}\).
It follows that \(\|g_\delta-g\|_{L^\infty}\to0\).

The assumed estimate at truncation one gives
\[
 |\gamma*g_\delta|\le C Mg_\delta
\]
almost everywhere. The convolution is continuous because
\[
 |(\gamma*g_\delta)(x+h)-(\gamma*g_\delta)(x)|
 \le\|\gamma(\,\cdot+h)-\gamma\|_{L^2}\|g_\delta\|_{L^2}\longrightarrow0.
\]
The maximal function of a bounded uniformly continuous function is
continuous as well, since
\[
 |Mh(x)-Mh(x')|
 \le\sup_z|h(z+x-x')-h(z)|.
\]
Hence the inequality holds at the origin. Now
\[
 |(\gamma*(g_\delta-g))(0)|
 \le\|\gamma\|_{L^2}\|g_\delta-g\|_{L^2}\to0,
\qquad
 Mg_\delta(0)\le Mg(0)+\|g_\delta-g\|_{L^\infty}.
\]
Taking the limit proves the assertion.
\end{proof}

\begin{lemma}\label{opt:annular-test}
Suppose \(\gamma\) is continuous on \(\{|x|>3\}\) and
\(|\gamma*g(0)|\le CMg(0)\) for all \(g\in \mathscr{C}_c^\infty\).
If \(r_j=2^j\), then
\[
 \sum_{j\ge j_0}r_j^2|\gamma(r_je_1)|<\infty, 
 \qquad j_0\ge3.
\]
\end{lemma}

\begin{proof}
Fix \(0\le\psi\in \mathscr{C}_c^\infty(B(0,1))\) with \(\int\psi=1\).
Set \(z_j=\gamma(r_je_1)\); omit terms for which \(z_j=0\).
Continuity allows \(0<\delta_j<r_j/10\) such that
\[
 \sup_{|y+r_je_1|<\delta_j}|\gamma(-y)-z_j|\le |z_j|/2.
\]
Define
\[
 \lambda_j=\frac{\overline{z_j}}{|z_j|},\qquad
 \phi_j(y)=r_j^2\delta_j^{-2}
       \psi\left(\frac{y+r_je_1}{\delta_j}\right),\qquad
 g_N=\sum_{j=j_0}^N\lambda_j\phi_j.
\]
Then \(\int\phi_j=r_j^2\), and
\[
 \Re\int\gamma(-y)\lambda_j\phi_j(y)\,dy
 \ge\frac12r_j^2|z_j|.
\]
If \(B(0,R)\) meets \(\supp\phi_j\), then
\(r_j-\delta_j<R\), hence \(r_j<10R/9<2R\).
Therefore
\[
 \int_{B(0,R)}|g_N|
 \le\sum_{r_j\le2R}r_j^2
 \le\frac43(2R)^2=\frac{16}3R^2,
 \qquad Mg_N(0)\le\frac{16}{3\pi}.
\]
The assumed convolution estimate now implies
\[
 \frac12\sum_{j=j_0}^N r_j^2|z_j|
 \le|(\gamma*g_N)(0)|\le\frac{16C}{3\pi}.
\]
The nonnegative partial sums are uniformly bounded, proving convergence.
\end{proof}

Proposition~\ref{prop:C} and Remark~\ref{rem:angular-integrability} supply every assertion except failure of
the pointwise estimate. Suppose that estimate held for all Schwartz
functions. It would extend, at truncation one, to
\[
 |T_{\Omega}^1 f|\le CM(T_{\Omega} f)\quad\text{almost everywhere},\qquad f\in L^2.
\]
Indeed, \(T_{\Omega}^1\) is \(L^2\)-bounded, and
\[
 \|M(T_{\Omega} f_j) - M(T_{\Omega} f)\|_{L^2}
 \le\|M(T_{\Omega}(f_j-f))\|_{L^2}\le C\|f_j-f\|_{L^2}.
\]
Subsequential almost-everywhere convergence passes the inequality to
the limit. Formula \eqref{eq:kernel-exact-L2} identifies this extension
with the integral defining \(T_{\Omega}^1f\).

For this example
\[
 m_{T_{\Omega}}(\xi)=-\pi\sin(2\arg\xi)\mu(\xi)
 =- 2\pi\mu(\xi)\xi_1\xi_2 |\xi|^{-2}.
\]
Lemmas~\ref{opt:range-density} and \ref{opt:annular-test} would imply
\(\sum_{j\ge3}4^j|\gamma(2^je_1)|<\infty\).
But \eqref{eq:main-tail} gives
\[
 4^j|\gamma(2^je_1)|
 \sim\frac{\varepsilon}{4\pi\mu(0)\log2}\frac1j,
\]
a contradiction. This proves Theorem~\ref{thm:c1}.

\subsection{Proof of Theorem~\ref{thm:higher}}
\label{sec:deduction-higher}
Fix \(n\ge3\), put \(d=n-1\), and choose the parameters of
Propositions~\ref{prop:D}--\ref{prop:F}. We write \(a=a_{n,D,\alpha}\),
\(A=A_{n,D,\alpha}\) and use \(A_t\) for the full quotient operator:
\[
 \widehat{A_t g}(\xi)=a(t\xi)\widehat g(\xi).
\]
Thus \(A_t\) acts on all variables, whereas \(A(t|D'|)\) acts only
on the transverse variables. We denote the Fourier multiplier operator
with symbol \(b\) by \(\operatorname{Op}(b)\).

By Proposition~\ref{prop:D}, \(\Omega_{n,D,\alpha}\) has the required
regularity. Since \(m_{T_{\Omega}^1}=a m_{T_{\Omega}}\) almost everywhere, dilation and
homogeneity give \(m_{T_{\Omega}^t}(\xi)=a(t\xi)m_{T_{\Omega}}(\xi)\) for each \(t>0\).

\smallskip
\noindent\emph{The relative estimate.}
The remainder
\[
 r^{(n)}(\xi)
 =a_{n,D,\alpha}(\xi)-A_{n,D,\alpha}(|\xi'|)
\]
satisfies the uniform square estimate of Proposition~\ref{prop:F}.
This estimate applies to all angular directions: the symmetry in Proposition~\ref{prop:E} gives \(r_{\pi-\delta}=r_\delta\), and on the polar axis we
choose \(a=1\), so \(r_0=r_\pi=1-A(0)=0\).
For \(g\in L^2(\mathbb R^n)\), put
\[
 F_x(v)=\operatorname{Op}(r^{(n)}(e^v\,\cdot\,))g(x).
\]
Plancherel in \(x\), Tonelli's theorem, and
\(\rho=e^v|\xi|\) give
\begin{align*}
 &\int_{\mathbb R^n}\int_{\mathbb R}
 (|F_x(v)|^2+|\partial_vF_x(v)|^2)\,dv\,dx\\
 &\le C\int_{\mathbb R^n}|\widehat g(\xi)|^2
 \int_0^\infty
 \left(|r^{(n)}(\rho\theta)|^2
 +|\mathcal D r^{(n)}(\rho\theta)|^2\right)
 \frac{d\rho}{\rho}\,d\xi
 \le C_{n,D,\alpha}\norm g_{L^2}^2,
 \qquad \theta=\xi/|\xi|.
\end{align*}
Here \(\partial_vF\) is initially a weak derivative; the identity follows
by testing against compactly supported smooth functions of \(v\).
It follows that \(F_x\in H^1(\mathbb R)\) for almost every \(x\).
Its continuous representative vanishes at both infinities: indeed,
\[
 |F_x(v)-F_x(w)|\le|v-w|^{1/2}\|F_x'\|_{L^2(\mathbb R)},
\]
so a failure to tend to zero would contradict \(F_x\in L^2\).
Consequently the fundamental theorem of calculus gives
\[
 \sup_v|F_x(v)|^2
 \le2\int_{\mathbb R}|F_x(v)|\,|F_x'(v)|\,dv
 \le\int_{\mathbb R}(|F_x(v)|^2+|F_x'(v)|^2)\,dv.
\]
Integration in \(x\) proves
\[
 \left\|\sup_{t>0}
 |\operatorname{Op}(r^{(n)}(t\,\cdot\,))g|\right\|_{L^2}
 \le C_{n,D,\alpha}\norm g_{L^2}.
\]
We verify that these representatives give the prescribed operators
at each fixed scale. Denote them by \(\widetilde F_x\); they may be
obtained by taking limits of local averages in \(v\). The preceding
estimates imply
\[
 \|\widetilde F_\cdot(v)-\widetilde F_\cdot(w)\|_{L^2_x}
 \le |v-w|^{1/2}\|\partial_v F\|_{L^2_{x,v}(\mathbb R^n\times\mathbb R)} .
\]
The original multiplier family is also continuous in \(L^2_x\):
by Plancherel its squared increment equals
\[
 (2\pi)^{-n}\int
 |r^{(n)}(e^v\xi)-r^{(n)}(e^w\xi)|^2|\widehat g(\xi)|^2\,d\xi
 \longrightarrow0 \quad (w\to v),
\]
by continuity along rays and the uniform bound in Proposition~\ref{prop:E}.
The two continuous maps agree for almost every \(v\), hence for every
\(v\). We can now intersect the full-measure sets in \(x\) for all
rational \(v\). For the profile term, \(k_A\in L^2(\R^d)\) by
Proposition~\ref{prop:E}, so continuity of its dilates in \(L^2\)
gives continuous scale representatives by convolution with almost every
\(L^2\) slice of \(g\). Combining this with
Proposition~\ref{prop:E}, the quotient operators \(A_t\) satisfy
\[
 \left\|\sup_{t>0}|A_tg|\right\|_{L^2}
 \le C_{n,D,\alpha}\norm g_{L^2}.
\]
For Schwartz \(f\), the multiplier identity \(T_{\Omega}^t=A_t T_{\Omega}\) holds
simultaneously almost everywhere for rational \(\log t\); continuity
in the scale extends it to all \(t>0\) on that set. Thus
\begin{equation}\label{hn-relative-conclusion}
 \norm{T_{\Omega}^*f}_{L^2}\le C_{n,D,\alpha}\norm{T_{\Omega} f}_{L^2}.
\end{equation}
The estimate extends to \(f\in L^2\) by density and Fatou's lemma,
first for the countable family of truncations with rational \(\log t\).
To pass to all scales for these inputs, write
\(K_t=K\1_{\{|x|>t\}}\). Polar integration gives, for \(s,t>0\),
\[
 \|K_t-K_s\|_{L^2}^2
 = n^{-1} \|\Omega\|_{L^2(\mathbb S^{n-1})}^2 |t^{-n}-s^{-n}|.
\]
Consequently, for every \(x\),
\[
 |T_{\Omega}^t f(x) - T_{\Omega}^sf(x)|
 \le\|K_t-K_s\|_{L^2}\|f\|_{L^2}\longrightarrow0\quad(t\to s).
\]
Thus the supremum over rational \(\log t\) equals the full supremum,
and \eqref{hn-relative-conclusion} holds for every \(L^2\) input.

\smallskip
\noindent\emph{Failure of the pointwise estimate.}
Choose a transverse direction \(\omega_*\) with \(P_D(\omega_*)\ne0\).
By the expansion at zero in Proposition~\ref{prop:E}, there are two positive radii \(u_1,u_2\) such
that \(A(u_1)\ne A(u_2)\).  Choose disjoint small neighborhoods
\(U_j\) of \(u_j\omega_*\), with compact closures avoiding
\(\{\eta:P_D(\eta)=0\}\), and nonnegative
\(\varphi_j\in \mathscr{C}_c^\infty(U_j)\) such that
\[
 \int\varphi_j(\eta)\,d\eta=1,\qquad
 \int A(|\eta|)\varphi_1(\eta)\,d\eta
 \ne\int A(|\eta|)\varphi_2(\eta)\,d\eta.
\]
The second condition follows by continuity after shrinking \(U_j\).
With \(\widehat h=\varphi_1-\varphi_2\), Fourier inversion gives
\begin{equation}\label{hn-choice-h}
 h(0)=0,\qquad
 [A_{n,D,\alpha}(|D'|)h](0)\ne0.
\end{equation}
Choose \(\psi\in\mathcal S(\mathbb R)\) with compactly supported
Fourier transform and \(\psi(0)=1\), and define
\[
 g_{\varepsilon,R}(x',x_n)
 =e^{iRx_n}h(x')\psi(x_n/\varepsilon),
 \qquad0<\varepsilon<1.
\]
Since \(|h(x')|\le C_h|x'|\) for \(|x'|\le1\), write the centered
ball average as
\[
 B_r(g)=\frac1{|B_n(0,r)|}\int_{B_n(0,r)}|g(x)|\,dx.
\]
For \(0<r\le\varepsilon\),
\[
 B_r(g_{\varepsilon,R})\le C_{h,\psi}r\le C_{h,\psi}\varepsilon.
\]
For \(\varepsilon<r\le1\), use
\[
 \int_{|x'|<r}|h(x')|\,dx'\le C_hr^{d+1}=C_hr^n,
 \qquad
 \int_{\mathbb R}|\psi(x_n/\varepsilon)|\,dx_n
 =\varepsilon\|\psi\|_{L^1(\mathbb R)}
\]
to obtain \(B_r(g_{\varepsilon,R})\le C_{h,\psi}r^{-n}r^n\varepsilon
=C_{h,\psi}\varepsilon\).  Finally, for \(r\ge1\),
\[
 B_r(g_{\varepsilon,R})
 \le C_nr^{-n}\|h\|_{L^1(\mathbb R^d)}\varepsilon\|\psi\|_{L^1(\mathbb R)}
 \le C_{h,\psi}\varepsilon.
\]
The uncentered maximal operator is bounded by a dimension-dependent
constant times the centered one.  Hence, uniformly in \(R\),
\begin{equation}\label{hn-thin-slab}
 M g_{\varepsilon,R}(0)
 \le C_{h,\psi}\varepsilon.
\end{equation}

The Fourier support of \(g_{\varepsilon,R}\) lies in
\(\{P_D(\xi')\ne0\}\), where the multiplier in Proposition~\ref{prop:D}
is smooth and nonvanishing. Hence
\[
 \widehat f_{\varepsilon,R}(\xi)
 =\frac{\widehat g_{\varepsilon,R}(\xi)}
 {m_{n,D,\alpha}(\xi)}
\]
defines a Schwartz function and \(T_{\Omega} f_{\varepsilon,R}=g_{\varepsilon,R}\).
If there holds 
\begin{equation}\label{hn-pointwise-main}
T_{\Omega}^* f(x) \le C M(T_{\Omega}f)(x), \quad \text{a.e. } x \in \Rn, 
\end{equation}
for every $f \in \mathcal{S}(\mathbb{R}^n)$, 
its unit truncation together with \eqref{hn-thin-slab} would imply
\[
 |A_1g_{\varepsilon,R}(0)|
 \lesssim M g_{\varepsilon,R}(0)
 \lesssim\varepsilon.
\]
Although \eqref{hn-pointwise-main} is stated almost everywhere, this
evaluation is legitimate: \(A_1g_{\varepsilon,R}\) is continuous, and the
maximal function of a bounded uniformly continuous function is continuous,
since
\[
 |Mg(x+h)-Mg(x)|
 \le \|g(\,\cdot+h)-g\|_{L^\infty}.
\]
Thus the almost-everywhere inequality extends to every point for this
Schwartz input.
For complete clarity about the translating Fourier support, Fourier
inversion and \(s=\varepsilon(\xi_n-R)\) give
\[
 A_1g_{\varepsilon,R}(0)
 =\frac1{(2\pi)^n}\int_{\mathbb R^d}\int_{\mathbb R}
 a_{n,D,\alpha}(\eta,R+s/\varepsilon)
 \widehat h(\eta)\widehat\psi(s)\,ds\,d\eta.
\]
For fixed \(\varepsilon>0\), the domain supporting
\(\widehat h(\eta)\widehat\psi(s)\) is compact and independent of
\(R\).  The uniform bound in Proposition~\ref{prop:E}
bounds the integrand by
\(C|\widehat h(\eta)\widehat\psi(s)|\in L^1(d\eta\,ds)\).
Thus the transverse limit in that proposition, dominated convergence, and \eqref{hn-choice-h} give
\begin{equation}\label{hn-pointwise-contradiction}
 \lim_{R\to\infty}A_1g_{\varepsilon,R}(0)
 =[A_{n,D,\alpha}(|D'|)h](0)\psi(0)\ne0.
\end{equation}

Letting first \(R\to\infty\) and then \(\varepsilon\downarrow0\)
gives a contradiction to \eqref{hn-pointwise-contradiction}. Taking \(\alpha=1/2\) and the least even
\(D\ge M+n+4\) yields the particular example in
Theorem~\ref{thm:higher}.

\section{Harmonic divisibility in the plane}
\label{sec:proof-A}\label{section-dimension-two}
\subsection{Planar multipliers}
For a \(\pi\)-periodic function \(h=\sum_{q\in\mathbb Z}h_qe^{2iq\theta}\),
write
\[
 \|h\|_{\A}=\sum_q|h_q|,\qquad
 \|h\|_{\A_1}=\sum_q(1+|q|)|h_q|.
\]
The weight is submultiplicative, so \(\A_1\) is a Banach algebra.
Cauchy--Schwarz gives
\begin{equation}\label{eq:weighted-wiener}
 \|h\|_{\A}\le C\|h\|_{H^1},\qquad
 \|h\|_{\A_1}\le C\|h\|_{H^2}.
\end{equation}
For \(h\in\A_1\), extend \(h\) homogeneously of degree zero and write \(h(D)\) for its
operator. Its convolution distribution is
\begin{equation}\label{eq:angular-kernel}
 h(D)\delta_0=h_0\delta_0+\pv L_h,\qquad
 L_h(re^{i\theta})=r^{-2}\omega_h(\theta),\qquad
 \omega_h(\theta)=\frac1\pi\sum_{q\ne0}(-1)^{|q|}|q|h_qe^{2iq\theta}.
\end{equation}
In particular
\[
 \|\omega_h\|_{L^\infty(\mathbb S^1)}\le\pi^{-1}\|h\|_{\A_1},\qquad
 h\in H^2\ \Longrightarrow\ \omega_h\in H^1\subset \mathscr{C}^{0,1/2}.
\]
To see this for every \(h\in\A_1\), truncate its Fourier series.
For polynomials the identity follows from \eqref{eq:normalization}.
The angular kernels converge uniformly, all with integral zero.
For \(\phi\in\mathcal S(\R^2)\) their principal values converge since
\[
 \int_{\R^2}
 \frac{|\phi(x)-\1_{\{|x|<1\}}\phi(0)|}{|x|^2}\,dx<\infty .
\]
The multipliers converge uniformly as well, which identifies the limit.

\begin{lemma}\label{lem:division}
If \(P_{2d}\ne0\) divides a nonzero planar harmonic polynomial \(P_{2k}\),
then \(k=dN\) for an integer \(N\). After a fixed rotation,
\[
 P_{2d}=A r^{2d}\sin u,\qquad
 P_{2k}=A_k r^{2k}\sin(Nu),\qquad u=2d\theta.
\]
If all the harmonic components are divisible and
\(\Omega\in H^s(\mathbb S^1)\), \(s=1,2\), then
\(\mu\in H^s\), and the defining partial sums converge in \(H^s\).
If \(\inf|\mu|>0\), then \(\mu^{-1}\in H^s\), with convergence of the
inverses of sufficiently large partial sums.
\end{lemma}
\begin{proof}
The zero lines of \(P_{2d}\) are separated by \(\pi/(2d)\). They must
also be zeros of \(P_{2k}\); comparison of two consecutive lines gives
\(k/d\in\mathbb N\), and fixes the phase. Moreover,
\begin{equation}\label{eq:rigid-block}
 \frac{\sin (Nu)}{\sin u}=\sum_{j=0}^{N-1}e^{i(N-1-2j)u}.
\end{equation}
The quotient numerator is, up to a fixed constant,
\[
 J(u)=\sum_{N\ge1}\frac{\varepsilon_N A_{dN}}{N}\sin (Nu),
 \qquad |\varepsilon_N|=1.
\]
Thus \(J\in H^{s+1}\) and \(J(0)=J(\pi)=0\).

Here is the required sine-division estimate:
\begin{equation}\label{eq:division-estimate}
 \|J/\sin u\|_{H^s}\le C_s\|J\|_{H^{s+1}}.
\end{equation}
Near zero,
\[
 \frac{J(u)}{\sin u}=\frac{u}{\sin u}\int_0^1J'(tu)\,dt.
\]
For \(0\le j\le s\), Minkowski's inequality and a change of variable give
\[
 \left\|\int_0^1t^j J^{(j+1)}(t\,\cdot)\,dt\right\|_{L^2(-a,a)}
 \le \int_0^1t^{j-1/2}\,dt\,
       \|J^{(j+1)}\|_{L^2(-a,a)}
 =\frac{\|J^{(j+1)}\|_{L^2(-a,a)}}{j+1/2}.
\]
The argument at \(\pi\) is identical, and away from these points division
is smooth. A partition of unity proves \eqref{eq:division-estimate}.
For nonsmooth \(J\), approximate in \(H^{s+1}\) and subtract fixed smooth
functions times the two trace errors to preserve both zeros. The estimate
then passes to the limit. Applying it to differences of partial sums
proves the asserted convergence.

In one dimension \(H^1\) is an algebra and embeds into \(\mathscr{C}^0\).
The formulas
\[
 (\mu^{-1})'=-\mu'/\mu^2,\qquad
 (\mu^{-1})''=2(\mu')^2/\mu^3-\mu''/\mu^2
\]
give the inverse assertions for \(s=1,2\); at \(s=2\) use
\(\mu'\in H^1\subset L^\infty\). The identity
\(\mu_N^{-1}-\mu^{-1}=\mu_N^{-1}\mu^{-1}(\mu-\mu_N)\)
gives convergence, since uniform convergence ensures
\(\inf|\mu_N|\ge\tfrac12\inf|\mu|\) eventually and the derivative
formulas then give \(\sup_{N\gg1}\|\mu_N^{-1}\|_{H^s}<\infty\).
\end{proof}

Set
\begin{equation}\label{eq:define-sk}
 s_k=\frac{\gamma_{2k}}{\gamma_{2d}}\frac{P_{2k}}{P_{2d}},
 \qquad S_k=s_k(D),\qquad U=\mu(D).
\end{equation}
The factor \(N\) in \eqref{eq:rigid-block} cancels
\(|\gamma_{2k}/\gamma_{2d}|=1/N\), so
\begin{equation}\label{eq:sk-wiener}
 \|s_k\|_{\A}\le C_{P_{2d}}\|P_{2k}\|_{L^2(\mathbb S^1)}.
\end{equation}

\subsection{Proof of Proposition~\ref{prop:A}}
The angular multiplier
\[
 m(\theta)=\sum_{K\ge1}\gamma_{2K}P_{2K}(\theta)
\]
belongs to \(H^2\), because
\[
 \sum_{K\ge1}(1+K^2)^2|\gamma_{2K}|^2\|P_{2K}\|_{L^2(\mathbb S^1)}^2
 \le C\sum_{K\ge1}(1+K^2)\|P_{2K}\|_{L^2(\mathbb S^1)}^2<\infty.
\]
It is real, continuous, not identically zero, and has mean zero.
Let \(G\) be the compactly supported principal-value kernel restricted
to \(\overline B\). Cancellation gives
\[
 \widehat G(\xi)=
 \int_{\mathbb S^1}\Omega(\omega)
 \int_0^1\frac{e^{-ir\omega\cdot\xi}-1}{r}\,dr\,d\sigma(\omega).
\]
The truncation at radius one is bounded by \(T_{\Omega}^*\).
Testing with \(\widehat f\in \mathscr{C}_c^\infty(\R^2\setminus\{0\})\)
localizes the resulting norm inequality to arbitrary frequency balls.
By Plancherel's theorem, 
\[
 |m(\theta)-\widehat G(t\theta)|\le C_2|m(\theta)|,
 \qquad
 |\widehat G(t\theta)|\le(1+C_2)|m(\theta)|.
\]
The inequalities initially hold almost everywhere in frequency;
continuity makes them pointwise for \(t\ne0\). The second also holds at
\(t=0\), since \(\widehat G(0)=0\).

For fixed \(\theta\), define \(F_\theta(z)=\widehat G(z\theta)\).
The identity
\[
 e^{-irza}-1=-irza\int_0^1e^{-isrza}\,ds,\qquad |a|\le1,
\]
gives the bound
\[
 |F_\theta(z)|\le \|\Omega\|_{L^1(\mathbb S^1)}\,|z|e^{|\operatorname{Im}z|}.
\]
Local uniform domination proves that \(F_\theta\) is entire, with
exponential type at most one. The preceding multiplier estimate bounds
it on the real axis. Bernstein's inequality for bounded entire
functions of exponential type \cite{Boas} therefore gives
\[
 |F_\theta^{(2p)}(0)|\le(1+C_2)|m(\theta)|,\qquad p\ge1.
\]
Differentiation under the integral sign gives
\[
 F_\theta^{(2p)}(0)=\frac{(-1)^p}{2p}A_{2p}(\theta),\qquad
 A_{2p}(\theta)=\int_{\mathbb S^1}
 \Omega(\omega)(\omega\cdot\theta)^{2p}\,d\sigma(\omega).
\]
With unnormalized measure on the circle, the trigonometric identity
\[
 \cos^{2p}t=2^{-2p}\binom{2p}{p}
 +2^{1-2p}\sum_{K=1}^p\binom{2p}{p-K}\cos(2Kt)
\]
gives
\begin{equation}\label{nec-triangular}
 A_{2p}=\sum_{K=1}^p c_{pK}P_{2K},\qquad
 c_{pK}=\pi2^{1-2p}\binom{2p}{p-K}>0.
\end{equation}
The induction can be made explicit. Define
\[
 D_p=\frac{2p(1+C_2)+\sum_{K=1}^{p-1}c_{pK}D_K}{c_{pp}},
 \qquad c_{pp}=\pi2^{1-2p}>0,
\]
starting with the empty sum for \(p=1\). At step \(p\),
\[
 |P_{2p}|\le\frac{|A_{2p}|+\sum_{K<p}c_{pK}|P_{2K}|}{c_{pp}}
 \le D_p|m|.
\]
Thus
\begin{equation}\label{nec-harmonic-bound}
 |P_{2p}(\theta)|\le D_p|m(\theta)|\quad(p\ge1).
\end{equation}
In particular every zero of \(m\) is a common zero of all harmonics.

Choose a zero \(\theta_0\) of \(m\). All its nonzero harmonics have the
aligned form
\[
 P_{2K}(r,\theta)=a_Kr^{2K}\sin(2K(\theta-\theta_0)).
\]
Let
\[
 g=\gcd\{K:a_K\ne0\},\qquad
 H(r,\theta)=r^{2g}\sin(2g(\theta-\theta_0)).
\]
Every \(P_{2K}\) is divisible by \(H\): all the distinct linear factors
of \(H\) are zero lines of \(P_{2K}\).
Their common zero set is exactly \(Z(H)\).
To justify the finite reduction, enumerate the active indices and put
\(g_j=\gcd(K_1,\ldots,K_j)\). Each \(g_j\) is a positive divisor of
\(K_1\), and \(g_{j+1}\mid g_j\), so this sequence stabilizes at \(g\).
For a sufficiently large finite set, B\'ezout's identity
\(g=\sum b_\ell K_\ell\) gives
\[
 K_\ell t\in\pi\mathbb Z\ \ (1\le\ell\le j)
 \quad\Longrightarrow\quad gt\in\pi\mathbb Z,
 \qquad t=2(\theta-\theta_0).
\]
The converse follows from \(g\mid K\).

Write
\[
 m=\gamma_{2g}H\nu.
\]
The \(H^2\) regularity of \(m\) and the sine-division estimate \eqref{eq:division-estimate}, after the
angular change of variables \(u=2g(\theta-\theta_0)\), imply
\(\nu\in H^1\subset \mathscr{C}^0\).
Off \(Z(H)\), a zero of \(\nu\) would be a zero of \(m\), hence a common
zero of all harmonics, which is impossible.
At \(u=j\pi\), the removable quotient is
\[
 \left.\frac{P_{2d}}H\right|_{u=j\pi}
 =a_d\frac dg(-1)^{(d/g-1)j}\ne0.
\]
For \(H\ne0\), \eqref{nec-harmonic-bound} gives
\[
 \left|\frac{P_{2d}}H\right|
 \le D_d|\gamma_{2g}|\,|\nu|.
\]
At each zero \(\theta_j\) of \(H\), continuity and the removable value yield
\[
 |\nu(\theta_j)|\ge
 \frac{|a_d|d}{gD_d|\gamma_{2g}|}>0.
\]
Hence \(\nu\) is real, continuous, nowhere zero, and has constant sign;
compactness also gives \(\inf|\nu|>0\).

Finally \(g=d\). Otherwise \(g<d\), and harmonic orthogonality gives
\[
 0=\int_{\mathbb S^1}mH\,d\sigma
 =\gamma_{2g}\int_{\mathbb S^1}H^2\nu\,d\sigma\ne0,
\]
a contradiction, since
\[
 \left|\int_{\mathbb S^1}H^2\nu\,d\sigma\right|
 \ge(\inf|\nu|)\int_{\mathbb S^1}H^2\,d\sigma>0.
\]
Thus \(H\) is a scalar multiple of \(P_{2d}\).
The asserted divisibility and nonvanishing follow, and
Lemma~\ref{lem:division} supplies the \(H^1\)
convergence of the defining quotient series.

\section{Construction of the correction kernel}
\label{sec:proof-B}
\subsection{Iterates of the Beurling transform}

Let \(\mathcal B\) denote the Beurling transform with Fourier
multiplier \(e^{-2i\theta}\). For \(k\ge1\), set
\begin{equation}\label{eq:block-bk}
 b_k(x)=\frac{k}{\pi}P_{k-1}^{(1,0)}(1-2|x|^2)\mathbf1_B(x)
 =\frac1\pi\sum_{a=0}^{k-1}(2a+1)P_a(1-2|x|^2)\mathbf1_B(x).
\end{equation}
Here \(B\) is the open unit disk, \(P_a\) is the Legendre polynomial,
and the second equality is the Christoffel--Darboux identity.
Angular Fourier coefficients use \(d\theta/(2\pi)\); sphere norms
and polar integration in the plane use \(d\theta\).

\begin{lemma}\label{lem:block-orbit}
For every \(k\ge1\),
\[
 \sup_{q\in\mathbb Z}\|\mathcal B^q b_k\|_{L^\infty}\le Ck^2.
\]
Moreover, for \(r>1\) and \(1\le q\le k\),
\begin{equation}\label{eq:block-exterior-exact}
 (\mathcal B^q b_k)(re^{i\theta})
 =\frac{(-1)^q q}{\pi r^2}e^{-2iq\theta}.
\end{equation}
\end{lemma}

\begin{proof}
We give both the interior and exterior estimates. Orthogonality in
\eqref{eq:block-bk} gives
\begin{equation}\label{eq:block-bk-l2}
 \|b_k\|_{L^2}^2
 =\frac1\pi\sum_{a=0}^{k-1}(2a+1)=\frac{k^2}{\pi}.
\end{equation}
For \(m\ge0\), an \(L^2\) input of pure angular mode
\(-2m\) with polynomial radial coefficient \(G(r^2)\) inside \(B\)
satisfies there
\begin{align}
 \mathcal B\{e^{-2im\theta}G(r^2)\}
 &=e^{-2i(m+1)\theta}\mathcal A_mG(r^2),\notag\\
 \mathcal A_mG(u)
 &=G(u)-(2m+1)u^{-m-1}\int_0^uG(v)v^m\,dv,\notag\\
 \mathcal A_m(u^a)&=\frac{a-m}{a+m+1}u^a.
 \label{eq:block-recurrence}
\end{align}
Here is a justification that also covers the noncompact inputs
arising after the first iteration. For \(p=\B^m b_k\), rotation
covariance gives \(p=e^{-2im\theta}G(r^2)\) and
\(\B p=e^{-2i(m+1)\theta}W(r^2)\). The multiplier identity
\(\bar\partial\B p=\partial p\), with
\(\partial=(\partial_1-i\partial_2)/2\), gives, on \(0<u=r^2<1\),
\[
 u W'(u)+(m+1)W(u)=uG'(u)-mG(u).
\]
This equation holds in distributions and its solutions differ from
\(\mathcal A_mG\) by \(c u^{-m-1}\). Since \(W\in L^2((0,1),du)\)
and \(\mathcal A_mG\) is polynomial, \(c=0\). The same argument
applies to any initial radial polynomial times \(\1_B\).
Thus for \(q\ge0\) the coefficient of \(\B^q b_k\) in \(B\)
is polynomial of degree at most \(k-1\), and vanishes for \(q\ge k\).
For \(0\le q<k\) call it \(W_{k,q}\). Unitarity and \eqref{eq:block-bk-l2} give
\[
 \|W_{k,q}\|_{L^2(0,1)}\le \frac{k}{\pi}.
\]
Every polynomial \(p\) of degree at most \(k-1\) satisfies
\[
 \|p\|_{L^\infty(0,1)}\le k\|p\|_{L^2(0,1)}.
\]
Indeed, expand in the orthonormal shifted Legendre basis and use
\(|P_a|\le1\) and \(\sum_{a<k}(2a+1)=k^2\).
This proves the interior \(Ck^2\) bound.

For the exterior estimate, let \(q\ge1\), \(r>1\), and \(x=r^{-2}\).
The Beurling-power kernel and the angular residue identity are
\begin{align*}
 K_{\mathcal B^q}(z)
 &=\frac{(-1)^q q}{\pi}\frac{\overline z^{\,q-1}}{z^{q+1}},\\
 \frac1{2\pi}\int_0^{2\pi}
 \frac{(1-\rho e^{-i\varphi})^{q-1}}{(1-\rho e^{i\varphi})^{q+1}}\,d\varphi
 &=\sum_{a=0}^{q-1}(-1)^a
 \binom{q-1}{a}\binom{q+a}{a}\rho^{2a}\\
 &=P_{q-1}^{(0,1)}(1-2\rho^2),\qquad 0\le\rho<1.
\end{align*}
Consequently, with \(A_k(t)=P_{k-1}^{(1,0)}(1-2t)\),
\begin{equation}\label{eq:block-residue}
 (\mathcal B^q b_k)(re^{i\theta})
 =\frac{(-1)^q e^{-2iq\theta}}{\pi}
 qxk\int_0^1 A_k(t)P_{q-1}^{(0,1)}(1-2xt)\,dt.
\end{equation}
Define
\[
 F_q(v)=vP_{q-1}^{(1,0)}(1-2v)
 =\tfrac12\{P_{q-1}(1-2v)-P_q(1-2v)\}.
\]
Then \(\|F_q\|_{L^\infty([0,1])}\le1\) on \([0,1]\), and
\(F_q'(v)=qP_{q-1}^{(0,1)}(1-2v)\). Integration by parts gives
\begin{align}
 qxk\int_0^1A_k(t)P_{q-1}^{(0,1)}(1-2xt)\,dt
 &=k\left[(-1)^{k-1}F_q(x)
 -\int_0^1 A_k'(t)F_q(xt)\,dt\right].
 \label{eq:block-variation-use}
\end{align}
The needed variation estimate is
\begin{equation}\label{eq:block-variation}
 \int_0^1|A_k'(t)|\,dt\le Ck.
\end{equation}
For \(k=1,2\) it follows directly from \(A_1=1\) and \(A_2=2-3t\).
For \(k\ge3\), put \(a=k-2\) and use
\(A_k'=-(k+1)P_{k-2}^{(2,1)}(1-2t)\). The standard Jacobi estimate
\cite[Theorem~7.32.2]{Szego} gives
\[
 |P_a^{(2,1)}(\cos\vartheta)|
 \le Ca^{-1/2}
 (\sin(\vartheta/2)+a^{-1})^{-5/2}
 (\cos(\vartheta/2)+a^{-1})^{-3/2}.
\]
Multiplication by \(\sin\vartheta\), followed by splitting at
\(\pi/2\), gives
\begin{align*}
 \int_0^\pi|P_a^{(2,1)}(\cos\vartheta)|\sin\vartheta\,d\vartheta
 &\le Ca^{-1/2}\left[
 \int_0^{\pi/2}\frac{t\,dt}{(t+a^{-1})^{5/2}}
 +\int_0^{\pi/2}\frac{t\,dt}{(t+a^{-1})^{3/2}}\right]\\
 &\le Ca^{-1/2}(a^{1/2}+1)\le C.
\end{align*}
This proves \eqref{eq:block-variation}. Equations
\eqref{eq:block-residue}--\eqref{eq:block-variation} prove the exterior
\(Ck^2\) estimate uniformly in \(q\). Negative powers follow by
conjugation, since \(b_k\) is real and radial.

It remains to prove the sharper formula
\eqref{eq:block-exterior-exact}. The reproducing kernel at zero for
polynomials of degree less than \(k\) in \(L^2((0,1),du)\) is
\[
 \sum_{a<k}(2a+1)P_a(1-2u)P_a(1)
 = k A_k(u)=\pi b_k(\sqrt u),\qquad 0<u<1.
\]
In polar coordinates \(u=|y|^2\), the angular integration gives
\(2\pi r\,dr=\pi\,du\). Hence
\[
 \int_B b_k(y)|y|^{2a}\,dy=
 \begin{cases}1,&a=0,\\0,&1\le a<k.\end{cases}
\]
For \(q\le k\), the Jacobi factor in the angular residue formula is a
polynomial of degree at most \(k-1\) in \(|y|^2\), with constant term
one. All its nonconstant terms therefore integrate to zero. This
proves \eqref{eq:block-exterior-exact}.
\end{proof}

\subsection{Estimates for normalized harmonic blocks}
\begin{proposition}\label{prop:block-normalized}
Fix \(d\ge1\). If \(k=dN\), write
\[
 E_{k,d}=\{-k+d,-k+3d,\ldots,k-d\},\qquad
 \mathcal D_{k,d,j}=\frac1N\sum_{e\in E_{k,d}}\mathcal B^{j+e}
 \quad(j\in\mathbb Z).
\]
Then
\begin{equation}\label{eq:block-main}
 \|\mathcal D_{k,d,j}b_k\|_{L^\infty}
 \le C_dk(1+|j|).
\end{equation}
\end{proposition}

\begin{proof}
The gain over the orbit estimate comes from a finite angular
generating polynomial. For \(a,q\ge0\), repeated use of
\eqref{eq:block-recurrence} and the hypergeometric expansion of
\(P_a(1-2u)\) gives, inside \(B\),
\[
 \mathcal B^q\{P_a(1-2r^2)\mathbf1_B\}(re^{i\theta})
 =e^{-2iq\theta}G_{a,q}(r^2),
 \qquad
 G_{a,q}(u)=\sum_{h=q}^a
 \frac{(-a)_h(a+1)_h}{(h-q)!(h+q)!}\,u^h,
\]
where an empty sum is zero. To check the coefficient, its original
value is \((-a)_h(a+1)_h/(h!)^2\), and the \(q\) Beurling steps
multiply it by \((h!)^2/((h-q)!(h+q)!)\).

The elementary Chebyshev expansion implies
\begin{equation}\label{eq:block-chebyshev-addition}
 (-1)^aU_{2a}(r\cos\theta)
 =\sum_{q=-a}^aG_{a,|q|}(r^2)e^{-2iq\theta}.
\end{equation}
Indeed, insert
\[
 U_{2a}(t)=\sum_{h=0}^a(-1)^h
 \binom{2a-h}{h}(2t)^{2a-2h}
\]
and expand powers of \(e^{i\theta}+e^{-i\theta}\).
The coefficient of \(e^{2iq\theta}\) is precisely
\[
 \sum_{h=|q|}^a
 \frac{(-1)^h(a+h)!}{(a-h)!(h-q)!(h+q)!}\,r^{2h},
\]
which is \(G_{a,|q|}(r^2)\).

For \(0\le r<1\), define
\[
 H_{k,r}(\theta)=
 \sum_{q=-k+1}^{k-1}(\mathcal B^q b_k)(re^{i\theta}).
\]
By \eqref{eq:block-bk} and \eqref{eq:block-chebyshev-addition},
\[
 H_{k,r}(\theta)
 =\frac1\pi\sum_{a=0}^{k-1}(2a+1)(-1)^aU_{2a}(r\cos\theta).
\]
Put \(s=\arcsin(r\cos\theta)\). Since
\[
 (-1)^aU_{2a}(\sin s)=\frac{\cos((2a+1)s)}{\cos s},
 \qquad
 \sum_{a=0}^{k-1}\sin((2a+1)s)=\frac{\sin^2(ks)}{\sin s},
\]
differentiation yields the exact identity
\begin{equation}\label{eq:block-generating-closed}
 H_{k,r}(\theta)=\frac1\pi\left[
 2k\frac{\sin(2ks)}{\sin(2s)}
 -\left(\frac{\sin(ks)}{\sin s}\right)^2\right].
\end{equation}
All apparent singularities are removable. The inequality
\(|\sin(kv)|\le k|\sin v|\) proves
\begin{equation}\label{eq:block-generating-bound}
 \sup_{0\le r<1}\|H_{k,r}\|_{L^\infty(\mathbb S^1)}\le3k^2/\pi.
\end{equation}

Put \(c=j+k-d\), and let \(\Pi_c\) select the entire residue
class \(q\equiv c\pmod{2d}\) among angular modes \(e^{-2iq\theta}\):
\[
 \Pi_cH(\theta)=\frac1{2d}\sum_{h=0}^{2d-1}
 e^{2\pi i ch/(2d)}H\left(\theta+\frac{\pi h}{2d}\right).
\]
This is a finite average of isometries, so
\(\|\Pi_cH\|_{L^\infty(\mathbb S^1)}\le\|H\|_{L^\infty(\mathbb S^1)}\).
Inside the Fourier support \(|q|<k\) of \(H_{k,r}\), the interval
\(j+E_{k,d}\) omits at most \(C_d(1+|j|)\) members of this residue
class. Indeed, these omitted modes lie in the portions of
\([-k+1,k-1]\) extending beyond the interval
\([j-k+d,j+k-d]\); their total length is at most
\(2d+2|j|\), and their spacing is \(2d\).
Every individual Fourier coefficient of \(H_{k,r}\) is bounded
by \(\|H_{k,r}\|_{L^\infty(\mathbb S^1)}\). Hence
\[
 \|\mathcal D_{k,d,j}b_k\|_{L^\infty(B)}
 \le\frac{Ck^2}{N}\{1+C_d(1+|j|)\}
 \le C_dk(1+|j|).
\]
For \(j=0\), there are no omitted modes: \(E_{k,d}\) is exactly
the indicated residue class within \(|q|<k\).

For the exterior, at most \(C_d(1+|j|)\) indices in \(j+E_{k,d}\)
satisfy \(|q|>k\): these lie in the portions of the translated
arithmetic progression that extend beyond \([-k,k]\).
All other terms are bounded by \(k/\pi\) by
\eqref{eq:block-exterior-exact} and conjugation; the \(q=0\) term
vanishes outside \(B\). Lemma~\ref{lem:block-orbit} bounds each
exceptional term by \(Ck^2\). Since \(N=k/d\),
\[
 \|\mathcal D_{k,d,j}b_k\|_{L^\infty(B^c)}
 \le Ck+\frac{Ck^2}{N}C_d(1+|j|)
 \le C_dk(1+|j|).
\]
This proves \eqref{eq:block-main}. Values on \(\partial B\) do not
affect any essential supremum.
\end{proof}

\begin{corollary}\label{cor:block-summation}
Suppose the planar harmonic divisibility condition holds, with
first harmonic \(P_{2d}\), and suppose \(\Omega\in H^2(\mathbb S^1)\).
Let \(S_k\) have the normalized quotient symbol
\[
 s_k=\frac{\gamma_{2k}}{\gamma_{2d}}\frac{P_{2k}}{P_{2d}},
 \qquad \gamma_{2k}=\frac{(-1)^k\pi}{k}.
\]
If the total quotient \(\mu\) is nonvanishing and
\(\mu^{-1}\in H^2\), then
\begin{equation}\label{eq:block-inverted}
 \|(U^{-1}S_k)b_k\|_{L^\infty}
 \le C_{P_{2d},\mu}k\|P_{2k}\|_{L^2(\mathbb S^1)},
\end{equation}
and \(\sum_k(U^{-1}S_k)b_k\) converges uniformly.
\end{corollary}

\begin{proof}
Rigid planar harmonic division gives \(k=dN\) whenever \(P_{2k}\ne0\).
After a fixed rotation,
\[
 P_{2d}=A\sin u,\qquad P_{2k}=A_k\sin(Nu),\qquad
 \frac{\sin(Nu)}{\sin u}
 =\sum_{h=0}^{N-1}e^{i(N-1-2h)u}.
\]
Thus \(S_k\) is a scalar of modulus \(|A_k/A|\), bounded by \(C_{P_{2d}}\|P_{2k}\|_{L^2(\mathbb S^1)}\), times the
normalized block of Proposition~\ref{prop:block-normalized};
rotation only conjugates its angular projection by translation.
Write
\(\mu^{-1}(\theta)=\sum_jv_je^{2ij\theta}\). Cauchy--Schwarz gives
\[
 \sum_j(1+|j|)|v_j|
 \le
 \bigg[\sum_j(1+j^2)^2|v_j|^2 \bigg]^{1/2}
 \bigg[\sum_j\frac{(1+|j|)^2}{(1+j^2)^2} \bigg]^{1/2}
 \le C\|\mu^{-1}\|_{H^2}.
\]
In the rotated coordinates multiplication by \(e^{2ij\theta}\)
shifts the Beurling exponent by \(-j\). Hence
\[
 \|(U^{-1}S_k)b_k\|_{L^\infty}
 \le |A_k/A|\sum_j |v_j|\|\mathcal D_{k,d,-j}b_k\|_{L^\infty}
 \le C_d |A_k/A| k\|v\|_{\A_1},\qquad v=\mu^{-1}.
\]
This proves \eqref{eq:block-inverted}. Finally,
\[
 \sum_k k\|P_{2k}\|_{L^2(\mathbb S^1)}
 \le
 \bigg[ \sum_k k^4\|P_{2k}\|_{L^2(\mathbb S^1)}^2 \bigg]^{1/2}
 \bigg[ \sum_k k^{-2} \bigg]^{1/2}<\infty.
\]
The Weierstrass criterion proves uniform convergence.
\end{proof}

\subsection{The truncation identity and compact support}
\label{sec:c2proof}

For the pure \(2k\)-th harmonic operator \(R_{2k}\), the radial factor
satisfies
\begin{equation}\label{eq:radial-factor}
 \frac{P_{2k}(x)}{|x|^{2k+2}}\1_{\{|x|>1\}}=R_{2k}b_k.
\end{equation}
This identity follows directly from the preceding computations.
The recurrence \eqref{eq:block-recurrence} kills every monomial of
\(b_k\) after \(k\) Beurling steps, whereas the exterior moment formula
\eqref{eq:block-exterior-exact} gives
\[
 \B^{\pm k}b_k=0\quad\text{in }B,\qquad
 \B^{\pm k}b_k=\B^{\pm k}\delta_0\quad\text{for }|x|>1.
\]
For \(P_{2k}=r^{2k}(a_k\cos2k\theta+c_k\sin(2k\theta))\), write
\[
 R_{2k}=\frac{\gamma_{2k}}2
 \bigl[(a_k+ic_k)\B^k+(a_k-ic_k)\B^{-k}\bigr].
\]
The two equalities above prove \eqref{eq:radial-factor} as an equality
of \(L^2\) functions, hence of distributions; the boundary circle is
irrelevant. The Jacobi formula \eqref{eq:block-bk} also agrees with
\cite[Proposition~2.2]{KKW}, whose hypergeometric expression here is
\[
 b_k(x)=\frac{k^2}{\pi}\,
 {}_2F_1(k+1,1-k;2;|x|^2)\1_B(x).
\]

Assume \eqref{eq:algebra} and \(\Omega\in H^2\). Define
\begin{equation}\label{eq:F-gamma-beta}
 F=\sum_{k\ge d}S_kb_k,\qquad
 \gamma=U^{-1}F,\qquad \beta=F-U\delta_0.
\end{equation}
These definitions also apply whenever
\(\sum k\|P_{2k}\|_{L^2(\mathbb S^1)}<\infty\) and \(\mu,\mu^{-1}\in\A_1\).
By \eqref{eq:block-bk-l2} and \eqref{eq:sk-wiener},
\[
 \sum_k\|S_kb_k\|_{L^2}\le C\sum_k k\|P_{2k}\|_{L^2(\mathbb S^1)}<\infty.
\]
Proposition~\ref{prop:block-normalized} and \eqref{eq:weighted-wiener}
give convergence of both \(F\) and \(\gamma\) in \(L^\infty\) as well.
All finite Beurling sums have continuous representatives on
\(\{|x|>1\}\). On that open set the supremum of a continuous function
equals its essential supremum. The block bound, first summed over the
Fourier coefficients of \(v=\mu^{-1}\) and then over \(k\), therefore
gives continuous representatives of \(F,\gamma\) there.

\begin{lemma}\label{lem:compact}
The distribution \(\beta\) is supported in \(\overline B\) and has mass
zero. Write \(a=\mu_0\) for the zeroth Fourier coefficient. Then
\begin{equation}\label{eq:beta-explicit}
 \beta=\1_BF-\pv(\1_BL_\mu)-a\delta_0,\qquad
 \int_BF=a.
\end{equation}
\end{lemma}
\begin{proof}
Every Beurling mode in \(S_k\) has \(|q|\le k-d<k\).
The exact exterior formula \eqref{eq:block-exterior-exact} therefore gives
\[
 S_kb_k=S_k\delta_0\quad\text{for }|x|>1.
\]
Since \(\sum S_kb_k\) converges in \(L^2\), and \(\sum S_k\delta_0\)
converges in distributions by \(\sum\|s_k\|_{L^\infty(\mathbb S^1)}<\infty\), their
difference is supported in \(\overline B\).

Each compact summand has Fourier transform
\[
 s_k(\xi/|\xi|)\,[\widehat b_k(\xi)-1],
\]
which tends to zero as \(\xi\to0\), since \(\int b_k=1\).
The Fourier transform of a compact distribution is smooth, so the
summand has mass zero. All supports lie in the same compact set; testing
against a fixed cutoff equal to one there passes mass zero to the limit.
Finally, \eqref{eq:angular-kernel} and equality for \(|x|>1\) give
\eqref{eq:beta-explicit}. The principal value has zero mass because its
angular part has mean zero; this proves \(\int_BF=a\).
\end{proof}

Summing \eqref{eq:radial-factor}, and using \(T=R_{2d}U\), proves
\begin{equation}\label{eq:factor-gamma}
 K\1_{B^c}=T\gamma.
\end{equation}
Here \(R_{2d}\) includes the amplitude of \(P_{2d}\).
The sums converge distributionally: on the left the angular series
converges uniformly, while on the right it converges through the
\(L^2\) definition of \(F\). Dilation gives
\begin{equation}\label{eq:truncation-quotient}
 T_tf=\gamma_t*(Tf),\qquad \gamma_t(x)=t^{-2}\gamma(x/t).
\end{equation}

\subsection{Decay of the correction kernel}
\begin{proposition}\label{prop:c2far}
Under the hypotheses of Proposition~\ref{prop:B}, with condition
\eqref{eq:algebra},
\[
 |\gamma(x)|\le C|x|^{-5/2}\qquad(|x|>3).
\]
\end{proposition}
\begin{proof}
Put \(v=\mu^{-1}\). Lemma~\ref{lem:division} gives
\(\mu,v\in H^2\), hence
\(\omega_\mu,\omega_v\in H^1\subset \mathscr{C}^{0,1/2}\).
For \(|x|=R>3\) and \(|y|\le1\),
\begin{align} \label{eq:holder-kernel-increment}
 |L_v(x-y)-L_v(x)|
 &\le CR^{-3}|y|\|\omega_v\|_{L^\infty(\mathbb S^1)}
   +CR^{-2}(|y|/R)^{1/2}[\omega_v]_{\mathscr{C}^{0,1/2}}
   \\ \notag
 &\le CR^{-5/2}|y|^{1/2}.
\end{align}
Indeed the radial coordinates differ by at most \(|y|\), and the angles
by at most \(C|y|/R\).

The identity \(\gamma=\delta_0+U^{-1}\beta\) holds in distributions
by multiplication on the Fourier side. For \(|x|>3\), compact support
and \eqref{eq:beta-explicit} give
\begin{align}\label{eq:far-absolute-formula}
 \gamma(x)
= \int_BF(y)[L_v(x-y)-L_v(x)]\,dy - \int_BL_\mu(y)[L_v(x-y)-L_v(x)]\,dy.
\end{align}
Both integrals are absolutely convergent: the second has radial bound
\[
 CR^{-5/2}\|\omega_\mu\|_{L^1(\mathbb S^1)}
 \int_0^1r^{-1/2}\,dr.
\]
The first is bounded by \(CR^{-5/2}\|F\|_{L^1(B)}\), proving the claim.

For completeness, the convolution identity with these nonsmooth kernels
is justified by angular smoothing of \(v\). Its smooth approximants
converge in \(H^2\), hence in \(\A_1\).
The block estimate gives the quantitative convergence
\[
 \|(v_\delta-v)(D)F\|_{L^\infty}
 \le C_{P_{2d}}\|v_\delta-v\|_{\A_1}
       \sum_{k\ge d}k\|P_{2k}\|_{L^2(\mathbb S^1)}\longrightarrow0.
\]
The sum is finite because \(\Omega\in H^2\). Moreover, the algebra
inequality and \(v\mu=1\) give
\[
 \|v_\delta\mu-1\|_{\A_1}
 \le\|v_\delta-v\|_{\A_1}\|\mu\|_{\A_1}\longrightarrow0,
 \qquad
 \sup_{|x|\ge3}|L_{v_\delta\mu-1}(x)|
 \le\frac1{9\pi}\|v_\delta\mu-1\|_{\A_1}.
\]
More explicitly, writing \(\gamma_\delta=v_\delta(D)F\),
\[
 v_\delta(D)\beta
 =\gamma_\delta-(v_\delta\mu)(D)\delta_0.
\]
For \(|x|>3\), the two integrals in \eqref{eq:far-absolute-formula},
with \(L_v\) replaced by \(L_{v_\delta}\), equal \(v_\delta(D)\beta\).
The product error tends to zero off the origin in the angular kernel
supremum norm by its \(\A_1\) convergence. Estimate
\eqref{eq:holder-kernel-increment} permits dominated convergence of both
integrals. Their limit therefore agrees with the Fourier-defined \(\gamma\).
\end{proof}

\begin{proof}[{\bf Proof of Proposition~\ref{prop:B}}]
The separate \(L^\infty\) and \(L^2\) estimates give \(\gamma\in L^\infty\cap L^2\);
Proposition~\ref{prop:c2far} then yields
\[
 |\gamma(x)|\le C(1+|x|)^{-5/2}.
\]
In particular \(\gamma\in L^1\), and \eqref{eq:factor-gamma} gives
\eqref{eq:truncation-quotient}. To identify the representatives for each
\(t>0\), both
\(K\1_{\{|x|>t\}}*f\) and \(\gamma_t*(Tf)\) are convolutions of two
\(L^2\) functions. For such a convolution,
\[
 |(p*q)(x+h)-(p*q)(x)|
 \le\|p(\,\cdot+h)-p\|_{L^2}\|q\|_{L^2}\longrightarrow0.
\]
Their distributional equality therefore holds everywhere for every
fixed \(t\). Taking the supremum introduces no exceptional-set issue.
This proves all assertions of Proposition~\ref{prop:B}.
\end{proof}

\section{A \texorpdfstring{\(\mathscr{C}^1\)}{C¹} counterexample in the plane}
\label{sec:proof-C}
\subsection{The relative \texorpdfstring{\(L^2\)}{L²} estimate}
\begin{lemma}
\label{lem:one-degree-maximal}
For
\[
 b_K(x)=\frac K\pi
 P_{K-1}^{(1,0)}(1-2|x|^2)\mathbf 1_{\{|x|<1\}},
 \qquad
 b_{K,t}(x)=t^{-2}b_K(x/t),
\]
there is an absolute constant \(C\) such that
\begin{equation}\label{eq:l2-radial-max}
 \sup_{t>0}|b_{K,t}*g|(x)\le CK\,Mg(x),
 \qquad
 \left\|\sup_{t>0}|b_{K,t}*g|\right\|_{L^2}
 \le CK\|g\|_{L^2}.
\end{equation}
Consequently, suppose that
\[
 \Omega=\sum_{K\ge1}P_{2K},\qquad
 \sum_{K\ge1}K\|P_{2K}\|_{L^2(\mathbb S^1)}<\infty,
\]
that the planar harmonic divisibility condition holds, and that its
quotient multiplier \(\mu=\sum_K s_K\) is bounded away from zero. Then
\begin{equation}\label{eq:l2-relative}
 \|T^*f\|_{L^2}\le C_\Omega\|Tf\|_{L^2}.
\end{equation}
\end{lemma}

\begin{proof}
The case \(K=1\) is immediate. For \(K\ge2\), the uniform Jacobi bound
with parameters \((1,0)\), as in \cite[Theorem~7.32.2]{Szego}, gives
\begin{equation}\label{eq:l2-jacobi-bound}
 |b_K(r)|
 \le C K^{1/2}
 (r+K^{-1})^{-3/2}
 \bigl(\sqrt{1-r^2}+K^{-1}\bigr)^{-1/2},
 \qquad 0\le r<1.
\end{equation}
Here \(r=\sin(\vartheta/2)\) when
\(1-2r^2=\cos\vartheta\), and replacing \(K-1\) by \(K\)
only changes the absolute constant. If \(0<r\le1/2\), the last
factor is bounded, so
\[
 |b_K(r)|\le C K^{1/2}r^{-3/2}.
\]
If \(1/2\le r<1\), the first factor in parentheses is bounded below
by \(1/2\), and the last factor is at most \(K^{1/2}\). Hence
\[
 |b_K(r)|\le CK.
\]
It follows that the radial decreasing integrable function
\[
 \eta_K(x)=C\bigl(K+K^{1/2}|x|^{-3/2}\bigr)
 \mathbf1_{\{|x|<1\}}
\]
majorizes \(|b_K|\). Its norm satisfies
\begin{equation}\label{eq:l2-majorant}
 \|\eta_K\|_{L^1}
 =2\pi C\int_0^1
 \bigl(K+K^{1/2}r^{-3/2}\bigr)r\,dr
 =\pi CK+4\pi C K^{1/2}\le C_1K.
\end{equation}
Here is the full radial-majorant argument. The superlevel sets of
\(\eta_K\) are balls \(B(0,R_K(\lambda))\). Tonelli's theorem gives
\[
 \begin{aligned}
 \eta_{K,t}*|g|(x)
 &=\int_0^\infty t^{-2}
      \int_{|y|<tR_K(\lambda)}|g(x-y)|\,dy\,d\lambda\\
 &\le Mg(x)\int_0^\infty\pi R_K(\lambda)^2\,d\lambda
 =\|\eta_K\|_{L^1} Mg(x).
 \end{aligned}
\]
This proves the pointwise estimate in \eqref{eq:l2-radial-max}; the \(L^2\) estimate
follows from the Hardy--Littlewood maximal theorem.

For the second assertion let \(R\) be the least-degree harmonic
Riesz transform, so that \(T=RU\), with multiplier \(U=\mu\).
Let \(S_K\) have multiplier \(s_K\). Keep \(U\) and \(T\) fixed, and write
\(G_K=S_KU^{-1}Tf=S_KRf\). For the partial angular sum
\(\Omega_{\le N}=\sum_{K\le N}P_{2K}\), \eqref{eq:radial-factor}
gives, for every \(f\in L^2\),
\begin{equation}\label{eq:l2-truncation-sum}
 T_t^{(\le N)} f=\sum_{K\le N} b_{K,t}*G_K.
\end{equation}
Both sides are continuous in \(x\), being convolutions of two \(L^2\)
functions. For fixed \(t>0\),
\[
 \|T_tf-T_t^{(\le N)}f\|_{L^\infty}
 \le \frac{\|\Omega-\Omega_{\le N}\|_{L^2(\mathbb S^1)}}{\sqrt2\,t}\|f\|_{L^2}\to0
\]
by \eqref{eq:kernel-exact-L2}. For \(H_K=\sup_{t>0}|b_{K,t}*G_K|\)
the supremum can be taken on rational scales, by continuity of
\(t\mapsto b_{K,t}\) in \(L^2\). Minkowski's inequality for finite
sums, followed by monotone convergence, gives
\begin{align*}
 \bigg\|\sum_{K>N}H_K \bigg\|_{L^2}
 \le C\sum_{K>N}K\|G_K\|_{L^2}
 \le C\|\mu^{-1}\|_{L^\infty(\mathbb S^1)}
       \bigg(\sum_{K>N}K\|s_K\|_{L^\infty(\mathbb S^1)} \bigg)\|Tf\|_{L^2} .
\end{align*}
The series on the right converges by \eqref{eq:sk-wiener}.
For each \(x,t\) we may pass to the limit in
\eqref{eq:l2-truncation-sum} and bound \(|T_tf(x)|\) by
\(\sum_K H_K(x)\), independently of \(t\). Taking \(N=0\) in the
last estimate proves \eqref{eq:l2-relative}.
\end{proof}

\subsection{The example and the cusp of the inverse kernel}
\label{cusp-section}

For odd integers \(K\ge3\), set
\[
 A_K=\frac{1}{K^2(\log K)^2},\qquad
 A_*=\sum_{\substack{K\ge3\\K\ {\rm odd}}}A_K,\qquad
 \varepsilon=\frac1{100}.
\]
Consider
\begin{equation}\label{cusp-candidate}
 \Omega(\theta)=\sin(2\theta)+
 \varepsilon\sum_{\substack{K\ge3\\K\ {\rm odd}}}
 A_K\sin(2K\theta).
\end{equation}
The series of first derivatives converges absolutely and uniformly,
because \(\sum K A_K<\infty\); hence \(\Omega\in \mathscr{C}^1(\mathbb S^1)\).
All its harmonics are divisible by \(P_2(x,y)=2xy\).
Since \(\gamma_{2K}/\gamma_2=1/K\) for odd \(K\), its aggregate quotient is
\begin{equation}\label{cusp-quotient}
 a(\theta)=1+\varepsilon u(\theta),\qquad
 u(\theta)=\sum_{\substack{K\ge3\\K\ {\rm odd}}}
 \frac{A_K}{K}\frac{\sin(2K\theta)}{\sin(2\theta)}.
\end{equation}
Here and below the quotients have their removable values on the zero set.
The identity
\[
 \frac{\sin(2K\theta)}{\sin(2\theta)}
 =\sum_{\substack{|q|<K\\q\ {\rm even}}}e^{2iq\theta}
\]
gives
\begin{equation}\label{cusp-coefficients}
 u(\theta)=c_0+
 2\sum_{\substack{q\ge2\\q\ {\rm even}}}c_q\cos(2q\theta),
 \quad
 c_0=\sum_{\substack{K\ge3\\K\ {\rm odd}}}\frac{A_K}{K},
 \quad
 c_q=\sum_{\substack{K>q\\K\ {\rm odd}}}
       \frac{1}{K^3(\log K)^2}.
\end{equation}
Thus \(u\) has period \(\pi/2\), \(\|u\|_{L^\infty(\mathbb S^1)}\le A_*\), and
\begin{equation}\label{cusp-positive}
 \frac12<a<\frac32,\qquad a(0)=1+\varepsilon A_*.
\end{equation}
Moreover,
\[
 c_q\sim \frac{1}{4q^2(\log q)^2},
 \qquad
 \sum_{q\ge2,\ q\ {\rm even}}q c_q<\infty.
\]

Consequently \(a\in \mathscr{C}^1\). In fact the stronger weighted Wiener estimate is
\[
 \|u\|_{\A_1}
 =\sum_{\substack{K\ge3\\K\ {\rm odd}}}
 \frac{A_K}{K}\left(K+\frac{K^2-1}{2}\right)
 \le\sum_{K\ge3}\frac{K+1}{K^2(\log K)^2}
 \le\frac43\int_2^\infty\frac{dt}{t(\log t)^2}
 =\frac{4}{3\log2}<2.
\]
Thus \(\varepsilon\|u\|_{\A_1}<1/50\). The Banach algebra Neumann series
\[
 v=a^{-1}=\sum_{j=0}^\infty(-\varepsilon u)^j
\]
converges in \(\A_1\). This proves the positive lower bound in
\eqref{cusp-positive} and supplies the inverse regularity used below.
Here the weighted norm uses the same \(e^{2iq\theta}\) convention as
\eqref{eq:weighted-wiener}.

Put \(D=|D_\theta|\), with \(D(e^{ik\theta})=|k|e^{ik\theta}\).
For a multiplier \(w\) of period \(\pi/2\), the angular part of its
nonconstant planar singular kernel is
\begin{equation}\label{cusp-kernel-normalization}
 \omega_w=\frac{1}{2\pi}Dw.
\end{equation}
Indeed, on \(e^{2iq\theta}\), where \(q\) is even, inverse Fourier
transformation multiplies the angular coefficient by
\(\gamma_{2|q|}^{-1}=|q|/\pi\). The usual rotation by \(\pi/2\) has no
effect for these indices.

\begin{lemma}\label{cusp-direct-lemma}
The angular kernel associated with \(u\) is continuous, and
\begin{equation}\label{cusp-direct-limit}
 \lim_{t\to0}\log(1/|t|)
 \bigl[\omega_u(0)-\omega_u(t)\bigr]=\frac{1}{4\pi}.
\end{equation}
Away from the zeros of \(\sin(2t)\), it is differentiable. For some
\(t_0>0\),
\begin{equation}\label{cusp-direct-derivative}
 |t\,\omega_u'(t)|\le C,\qquad 0<|t|<t_0.
\end{equation}
\end{lemma}

\begin{proof}
We first establish the coefficient bounds and monotonicity needed
for summation by parts. For \(x\ge2\), write
\[
 f(x)=\frac1{x^3(\log x)^2},\qquad
 c(x)=\sum_{j\ge0}f(x+1+2j).
\]
Thus \(c(q)=c_q\) for even integers \(q\ge2\). The derivative series
converge locally uniformly. With \(L=\log x\), direct differentiation
gives
\[
 \begin{aligned}
 f'(x)&=-x^{-4}(3L^{-2}+2L^{-3}),\\
 f''(x)&=x^{-5}(12L^{-2}+14L^{-3}+6L^{-4}),\\
 f'''(x)&=-x^{-6}(60L^{-2}+94L^{-3}+72L^{-4}+24L^{-5}).
 \end{aligned}
\]
On each interval \(I_j=[x+2j,x+2j+2]\), Taylor's formula at its
midpoint \(m_j=x+2j+1\) yields
\[
 \bigg|f(m_j)-\frac12\int_{I_j}f(s)\,ds \bigg|
 \le C\int_{I_j}|f''(s)|\,ds.
\]
Summing this inequality, and applying the same argument to \(f'\),
proves
\[
 \begin{aligned}
 c(x) = \frac12\int_x^\infty f(s)\,ds+O(|f'(x)|)
 \quad \text{ and } \quad
 c'(x) = -\frac12f(x)+O(|f''(x)|).
 \end{aligned}
\]
Here we used \(f''\ge0\), \(f'''\le0\), and the vanishing of these
derivatives at infinity.

Integration by parts gives the exact identity
\[
 \int_x^\infty f(s)\,ds
 =\frac1{2x^2(\log x)^2}-J(x),\qquad
 J(x)=\int_x^\infty\frac{ds}{s^3(\log s)^3},
\]
where
\[
 \frac3{8x^2(\log(2x))^3}
 \le J(x)\le\frac1{2x^2(\log x)^3}.
\]
It follows that
\[
 \begin{aligned}
 c(x) = \frac{1+O((\log x)^{-1})}{4x^2(\log x)^2}
 \quad \text{ and } \quad
 (xc(x))' = -\frac{1+O((\log x)^{-1})}{4x^2(\log x)^2}<0
 \end{aligned}
\]
for sufficiently large \(x\). Keeping the cancellation of the leading
terms in the derivative of \(x^2c(x)\), we obtain
\[
 (x^2c(x))'
 =-xJ(x)+O\!\left(x^{-3}(\log x)^{-2}\right)<0
\]
for large \(x\). The last inequality follows from the displayed lower
bound for \(J\), since the ratio of the error to that lower bound
for \(xJ(x)\) is \(O((\log x)/x^2)\).
Moreover, \(x^2c(x)\to0\).
Thus both \(qc_q\) and \(q^2c_q\), indexed by even integers,
are eventually decreasing.

By \eqref{cusp-kernel-normalization},
\[
 \omega_u(t)=\frac2\pi
 \sum_{\substack{q\ge2\\q\ {\rm even}}}qc_q\cos(2qt).
\]
The series converges absolutely and uniformly, because
\(qc_q\le C/[q(\log q)^2]\). This proves continuity.
Let \(N=|t|^{-1}\), with \(N\) sufficiently large. For the low
frequencies, \(1-\cos(2qt)\le2q^2t^2\) gives
\[
 \begin{aligned}
 \sum_{\substack{q\le N\\q\ {\rm even}}}
 qc_q(1-\cos(2qt))
 &\le \frac C{N^2}\sum_{2\le q\le N}\frac q{(\log q)^2}
 \le \frac C{N^2}
 \left(N+\frac{N^2}{(\log N)^2}\right)
 \le\frac C{(\log N)^2}.
 \end{aligned}
\]
The second inequality splits the sum at \(q=\sqrt N\).

For the nonoscillatory tail, the preceding coefficient expansion is
uniform for \(q>N\), and therefore
\[
 \begin{aligned}
 \sum_{\substack{q>N\\q\ {\rm even}}}qc_q
 &=\frac14\sum_{\substack{q>N\\q\ {\rm even}}}
       \frac1{q(\log q)^2}
   +O\! \bigg(\sum_{q>N}\frac1{q(\log q)^3} \bigg)\\
 &=\frac18\int_N^\infty\frac{ds}{s(\log s)^2}
   +O\! \bigg(\frac1{N(\log N)^2}
             +\frac1{(\log N)^2} \bigg)\\
 &=\frac1{8\log N}+O((\log N)^{-2}).
 \end{aligned}
\]
The sum--integral comparison in the second line uses the mesh of
width two and monotonicity of \(s^{-1}(\log s)^{-2}\).

For \(0<|t|<\pi/8\), geometric summation over even indices gives
\[
 \bigg|\sum_{j=p}^{P}e^{4ijt} \bigg|
 \le\frac2{|1-e^{4it}|}
 =\frac1{|\sin(2t)|}\le\frac C{|t|}.
\]
If \(Q\) is the first even integer larger than \(N\), Abel summation
and the eventual decrease of \(qc_q\) consequently imply
\[
 \bigg|\sum_{\substack{q>N\\q\ {\rm even}}}
 qc_q\cos(2qt) \bigg|
 \le \frac{CQc_Q}{|t|}
 \le\frac C{(\log N)^2}.
\]
Combining the low frequencies and these two tail estimates yields
\[
 \omega_u(0)-\omega_u(t)
 =\frac1{4\pi\log(1/|t|)}
   +O\!\left((\log(1/|t|))^{-2}\right),
\]
which proves \eqref{cusp-direct-limit}.

Finally, the eventually decreasing sequence \(q^2c_q\) tends to zero.
The same Abel-summation estimate proves that
\[
 -\frac4\pi
 \sum_{\substack{q\ge2\\q\ {\rm even}}}
 q^2c_q\sin(2qt)
\]
converges uniformly on every compact interval avoiding
\((\pi/2)\mathbb Z\). Since the original series converges uniformly,
termwise differentiation is valid on these intervals. If \(Q_0\)
is a sufficiently large fixed even integer, its derivative satisfies
\[
 \begin{aligned}
 |\omega_u'(t)|
 &\le \frac4\pi
      \sum_{\substack{2\le q<Q_0\\q\ {\rm even}}}q^2c_q
      +\frac{CQ_0^2c_{Q_0}}{|\sin(2t)|}
 \le \frac C{|t|},\qquad 0<|t|<t_0,
 \end{aligned}
\]
for a fixed \(t_0<\pi/8\). This proves
\eqref{cusp-direct-derivative}.
\end{proof}

\begin{remark}\label{rem:cusp-not-h2}
Parseval's identity gives
\[
 \|\Omega\|_{H^2}^2
 \ge c\varepsilon^2
 \sum_{\substack{K\ge3\\K\ {\rm odd}}}
 K^4 A_K^2
 =c\varepsilon^2
 \sum_{\substack{K\ge3\\K\ {\rm odd}}}
 \frac1{(\log K)^4}=\infty.
\]
For example, the subsum over odd \(2^j\le K<2^{j+1}\) is at least
\(c\,2^j/(j+1)^4\). Since \(\mathscr{C}^2(\mathbb S^1)\subset H^2(\mathbb S^1)\),
the example lies outside the sufficient regularity class.
\end{remark}

\begin{lemma}\label{cusp-reciprocal-lemma}
Suppose \(a\) is positive and Lipschitz on the circle. Then,
distributionally,
\begin{equation}\label{cusp-reciprocal-identity}
 D(a^{-1})=-a^{-2}Da-R_a,
\end{equation}
where the absolutely convergent remainder is
\begin{equation}\label{cusp-remainder}
 R_a(\theta)=\frac1{4\pi}
 \int_{-\pi}^{\pi}
 \frac{[a(\theta)-a(\theta-t)]^2}
 {a(\theta)^2a(\theta-t)\sin^2(t/2)}\,dt.
\end{equation}
If \(0<\eta\le a\le A\) and \(\operatorname{Lip}(a)\le L\), then
\begin{equation}\label{cusp-remainder-modulus}
 |R_a(\theta+h)-R_a(\theta)|
 \le C_{\eta,A,L}|h|\log(e/|h|),\qquad 0<|h|\le\tfrac12.
\end{equation}
\end{lemma}

\begin{proof}
The normalization is
\[
 Df(\theta)=\frac1{4\pi}\pv\!
 \int_{-\pi}^{\pi}
 \frac{f(\theta)-f(\theta-t)}{\sin^2(t/2)}\,dt.
\]
For every nonzero integer \(\ell\),
\[
 \frac{1-\cos(\ell t)}{\sin^2(t/2)}
 =2 \bigg|\sum_{j=0}^{|\ell|-1}e^{ijt} \bigg|^2,
 \qquad
 \int_{-\pi}^{\pi}
 \frac{1-\cos(\ell t)}{\sin^2(t/2)}\,dt=4\pi|\ell|.
\]
The odd imaginary part has zero principal value. Thus the displayed
integral operator has multiplier \(|\ell|\) on every mode
\(e^{i\ell\theta}\), and annihilates constants, proving the normalization
for trigonometric polynomials and hence for smooth functions.
The algebraic identity
\[
 \frac1{a_\theta}-\frac1{a_\phi}
 +\frac{a_\theta-a_\phi}{a_\theta^2}
 =-\frac{(a_\theta-a_\phi)^2}{a_\theta^2a_\phi}
\]
proves~\eqref{cusp-reciprocal-identity} first for smooth \(a\).
Smooth positive approximations converge in \(H^1\), and \(D:H^1\to L^2\)
is bounded. The remainders converge uniformly, by splitting their
integrals into \(|t|\le\delta\) and \(|t|>\delta\) and using the uniform
Lipschitz bounds. This proves the distributional identity in the
Lipschitz case.

Write \(\delta_ta(\theta)=a(\theta)-a(\theta-t)\). Then
\[
 |\delta_ta(\theta)|\le L|t|
 \quad \text{ and } \quad
 |\delta_ta(\theta+h)-\delta_ta(\theta)|
 \le2L\min(|h|,|t|).
\]
The change in the squared numerator is at most
\(CL^2|t|\min(|h|,|t|)\). The factors
\(a(\theta)^{-2}a(\theta-t)^{-1}\) change by at most \(C_{\eta,A,L}|h|\).
Since \(\sin^{-2}(t/2)\lesssim t^{-2}\), the numerator change contributes
\[
 C\int_0^\pi\frac{\min(|h|,t)}t\,dt
 \le C|h|\log(e/|h|),
\]
and the change in the remaining factors contributes \(O(|h|)\).
This proves~\eqref{cusp-remainder-modulus}. In particular,
\(R_a\in \mathscr{C}^\alpha\) for every \(0<\alpha<1\).
\end{proof}

\begin{proposition}
\label{cusp-inverse-proposition}
For \(a\) in~\eqref{cusp-quotient} and \(v=a^{-1}\),
\begin{equation}\label{cusp-inverse-limit}
 \lim_{t\to0}\log(1/|t|)
 [\omega_v(t)-\omega_v(0)]
 =\frac{\varepsilon}{4\pi a(0)^2}>0.
\end{equation}
Moreover,
\begin{equation}\label{cusp-inverse-decomposition}
 \omega_v=-\varepsilon a^{-2}\omega_u-\frac1{2\pi}R_a,
 \qquad a^{-2}\in \mathscr{C}^1,\quad R_a\in \mathscr{C}^{1/2}.
\end{equation}
\end{proposition}

\begin{proof}
Apply~\eqref{cusp-reciprocal-identity} and
\eqref{cusp-kernel-normalization}. The coefficient \(a^{-2}\) is
Lipschitz, \(\omega_u\) is bounded, and the remainder has modulus
\(O(|t|\log(e/|t|))\). Hence
\[
 \omega_v(t)-\omega_v(0)
 =-\varepsilon a(0)^{-2}
   [\omega_u(t)-\omega_u(0)]
   +O(|t|\log(e/|t|)).
\]
Equation~\eqref{cusp-direct-limit} proves the stated limit.
\end{proof}

\subsection{The correction kernel for the example}
\label{sec:example-correction}
In the rest of the proof \(a=\mu\), \(U=a(D)\), and \(v=a^{-1}\).
Take \(s_1=1\) and, for odd \(K\ge3\),
\[
 s_K(\theta)=\frac{\varepsilon A_K}{K}
 \sum_{\substack{|q|<K\\q\ {\rm even}}}e^{2iq\theta}.
\]
All other \(s_K\) vanish. In particular
\[
 \sum_K K\|s_K\|_{\A}
 =1+\varepsilon\sum_{\substack{K\ge3\\K\ {\rm odd}}}K A_K<\infty.
\]
Proposition~\ref{prop:block-normalized} therefore gives
\[
 F=\sum_KS_Kb_K\in L^2\cap L^\infty
 \quad \text{ and } \quad
 \gamma=v(D)F\in L^2\cap L^\infty.
\]
These series, including the expansion of \(v\) in Beurling powers,
converge uniformly, because \(v\in\A_1\). All individual terms are
continuous outside the closed disk; hence \(F,\gamma\) have continuous
representatives there. Lemma~\ref{lem:compact} applies and
\[
 \beta=F-U\delta_0,\qquad \supp\beta\subseteq\overline B,\qquad
 \langle\beta,1\rangle=0.
\]
Also \(F=L_a\) on \(\{|x|>1\}\), and \(\omega_a=\varepsilon\omega_u\)
is bounded. The multiplier of \(\gamma\) is bounded:
\[
 \|\widehat\gamma\|_{L^\infty}
 \le\|v\|_{L^\infty(\mathbb S^1)}\sum_K\|s_K\|_{L^\infty(\mathbb S^1)}\|b_K\|_{L^1}
 \le C\|v\|_{L^\infty(\mathbb S^1)}\sum_K K\|s_K\|_{L^\infty(\mathbb S^1)}<\infty.
\]
Thus the identities \eqref{eq:factor-gamma}--\eqref{eq:truncation-quotient}
also hold for this example. Lemma~\ref{lem:one-degree-maximal} proves its
relative \(L^2\) estimate. It remains to prove the exact logarithmic
tail used in Section~\ref{sec:reduction}.

\subsection{Transverse projection and decay along a ray}

The projection argument below keeps track of the atom at the origin.
That atom is essential: a merely formal integration of a
principal-value kernel along a line would miss its coefficient.

Write \(B=\{x\in\mathbb R^2:|x|<1\}\).
In the notation already established, let
\[
 U\delta_0=a_{\mathrm{av}}\delta_0+\pv L_U
 \quad \text{ and } \quad
 L_U(r\cos\theta,r\sin\theta)=r^{-2}\omega_U(\theta),
\]
where \(\omega_U\) is bounded, has zero angular mean, and is
antipodally even: \(\omega_U(\theta+\pi)=\omega_U(\theta)\).
Suppose \(F\) is bounded on \(B\), \(F=L_U\) off \(\overline B\),
and
\[
 \beta=F-U\delta_0,\qquad
 \operatorname{supp}\beta\subseteq\overline B,\qquad
 \langle\beta,1\rangle=0.
\]
Thus
\begin{equation}\label{opt:beta-explicit}
 \beta=\mathbf1_BF
 -\pv (\mathbf1_BL_U)-a_{\mathrm{av}}\delta_0.
\end{equation}
In particular \(\int_BF=a_{\mathrm{av}}\).
Set
\[
 a_*=\mu(\pi/2).
\]
This directional value is distinct from the angular average
\(a_{\mathrm{av}}\).

\begin{lemma}\label{opt:projection}
Let \(\pi(x,t)=t\). For a cutoff \(\chi_0\in \mathscr{C}_c^\infty(\R^2)\)
equal to one near \(\overline B\), define
\[
 \langle\pi_*\beta,\varphi\rangle
 :=\langle\beta,\chi_0(x,t)\varphi(t)\rangle.
\]
Compact support makes this independent of \(\chi_0\). Then
\begin{equation}\label{opt:projection-formula}
 \pi_*\beta=\eta(t)\,dt-a_*\delta_0,
 \qquad
 \eta\in L^\infty(\mathbb R),\quad
 \operatorname{supp}\eta\subseteq[-1,1],\quad
 \int\eta=a_*.
\end{equation}
More precisely, almost everywhere,
\begin{equation}\label{opt:eta-formula}
 \eta(t)=\int_{x^2+t^2<1}F(x,t)\,dx+h(t),
 \qquad
 h(t)=\int_{x^2+t^2>1}L_U(x,t)\,dx.
\end{equation}
The latter integral is absolutely convergent and \(h\) is bounded,
supported in \([-1,1]\).
\end{lemma}

\begin{proof}
For \(|t|\le1/2\), the domain in the definition of \(h\) forces
\(|x|\ge\sqrt3/2\), so
\[
 |h(t)|\le
 \|\omega_U\|_{L^\infty(\mathbb S^1)}
 \int_{|x|\ge\sqrt3/2}\frac{dx}{x^2}\le C\|\omega_U\|_{L^\infty(\mathbb S^1)}.
\]
For \(1/2\le|t|\le1\),
\[
 |h(t)|\le\|\omega_U\|_{L^\infty(\mathbb S^1)}
 \int_{\mathbb R}\frac{dx}{x^2+t^2}
 \le2\pi\|\omega_U\|_{L^\infty(\mathbb S^1)}.
\]
If \(t>1\), the integration is over the whole line; with
\(x=t\cot\theta\),
\[
 h(t)=\frac1t\int_0^\pi\omega_U(\theta)\,d\theta=0.
\]
The same holds for \(t<-1\). This proves the assertions about \(h\)
and the boundedness and support of \(\eta\).

We first identify the full projection of \(U\delta_0\) in the
distributional sense. Choose \(\chi\in \mathscr{C}_c^\infty(\mathbb R)\)
with \(\chi(0)=1\). For \(\varphi\in \mathscr{C}_c^\infty(\mathbb R)\),
Fourier inversion and the change of variables \(u=R\xi_1\) give
\[
 \begin{split}
 &\lim_{R\to\infty}
 \langle U\delta_0,\chi(x/R)\varphi(t)\rangle\\
 &\qquad=
 \lim_{R\to\infty}\frac1{(2\pi)^2}
 \int_{\mathbb R^2}
 \mu(u/R,\zeta)\widehat\chi(-u)\widehat\varphi(-\zeta)
 \,du\,d\zeta
 =a_*\varphi(0).
 \end{split}
\]
Indeed \(\mu(u/R,\zeta)\to a_*\) for \(\zeta\ne0\), by continuity of \(\mu\) on the circle,
homogeneity and evenness, and dominated convergence applies to the integrable
majorant
\(\|\mu\|_{L^\infty(\mathbb S^1)}|\widehat\chi(-u)\widehat\varphi(-\zeta)|\).
The spatial limit is also well defined: outside a fixed disk and
on any fixed \(t\)-strip, \(L_U(x,t)=O(x^{-2})\).
Using \eqref{opt:beta-explicit}, adding back the exterior kernel,
and passing to this limit yields
\[
 \langle\pi_*\beta,\varphi\rangle
 =\int\left(\int_{x^2+t^2<1}F(x,t)\,dx+h(t)\right)
 \varphi(t)\,dt-a_*\varphi(0).
\]
This proves \eqref{opt:projection-formula}. Its mass identity follows
from \(\langle\beta,1\rangle=0\).
\end{proof}

Here is an explicit regularization of this projection which also
permits continuous transverse test functions. For \(0<\varepsilon<1\)
put
\[
 \beta_\varepsilon=\mathbf1_BF
 -\mathbf1_{\{\varepsilon<|y|<1\}}L_U-a_{\mathrm{av}}\delta_0.
\]
Homogeneity and Fubini give, almost everywhere,
\begin{equation}\label{opt:annular-projection}
 \int_{\varepsilon^2<x^2+t^2<1}L_U(x,t)\,dx
 =\varepsilon^{-1}h(t/\varepsilon)-h(t).
\end{equation}
Consequently
\begin{equation}\label{opt:truncated-projection}
 \pi_*\beta_\varepsilon
 =\eta(t)\,dt-a_{\mathrm{av}}\delta_0
       -\varepsilon^{-1}h(t/\varepsilon)\,dt.
\end{equation}
Their total variations satisfy the explicit uniform bound
\[
 \|\pi_*\beta_\varepsilon\|_{\mathrm{TV}}
 \le \|\eta\|_{L^1(\mathbb R)}+|a_{\mathrm{av}}|+\|h\|_{L^1(\mathbb R)}.
\]
Moreover,
\[
 \int h=a_*-a_{\mathrm{av}},
\]
by integrating \eqref{opt:eta-formula} and using
\(\int_BF=a_{\mathrm{av}}\). Thus, for every continuous function
\(\varphi\) on a neighborhood of \([-1,1]\),
\begin{equation}\label{opt:continuous-projection}
 \lim_{\varepsilon\downarrow0}
 \langle\pi_*\beta_\varepsilon,\varphi\rangle
 =\int\eta(t)\varphi(t)\,dt-a_*\varphi(0).
\end{equation}
Indeed the only limit to check is
\[
 \int h(s)\varphi(\varepsilon s)\,ds
 \longrightarrow\varphi(0)\int h(s)\,ds,
\]
because
\[
 \left|\int h(s)[\varphi(\varepsilon s)-\varphi(0)]\,ds\right|
 \le\|h\|_{L^1(\mathbb R)}
       \sup_{|t|\le\varepsilon}|\varphi(t)-\varphi(0)|
 \longrightarrow0.
\]
This avoids treating an arbitrary continuous function as a valid
test function for the original principal-value distribution.

We next apply the projection to the inverse kernel. Write
\[
 U^{-1}\delta_0=b_{\mathrm{av}}\delta_0+
\pv L_v,\qquad
 L_v(r,\theta)=r^{-2}\omega_v(\theta).
\]
Set \(f=-\varepsilon a^{-2}\omega_u\) and \(H=-R_a/(2\pi)\)
on the entire circle. The inverse-kernel calculation gives, in local
angular coordinates about each axis,
\begin{equation}\label{opt:inverse-decomposition-used}
 \omega_v=f+H,\qquad
 f\in \mathscr{C}^0,\quad |t f'(t)|\le C\ (t\ne0),\qquad
 H\in \mathscr{C}^{0,1/2}.
\end{equation}
The derivatives in this display are required only off the axis.
The derivative series in Lemma~\ref{cusp-direct-lemma} is locally
uniformly convergent away from the axes. Thus \(f\) is \(\mathscr{C}^1\) there
and the weighted bound holds for \(0<|t|\le3/4\) in local angular
coordinates about each axis.
It also provides
\begin{equation}\label{opt:inverse-cusp-used}
 \omega_v(t)-\omega_v(0)
 =\frac{\kappa+o(1)}{\log(1/|t|)}
 \quad(t\to0),\qquad
 |\omega_v(t)-\omega_v(0)|
 \le\frac{C}{\log(e/|t|)}.
\end{equation}
Here \(\kappa\ne0\). The constants and the sign of \(\kappa\) are
specified in the inverse-kernel computation.

\begin{lemma}\label{opt:tail}
Under the preceding hypotheses and the weighted Wiener convergence
established above,
\begin{equation}\label{opt:tail-formula}
 \gamma(re_1)=\frac1{r^2}
 \int_{-1}^1\eta(t)
       \bigl[\omega_v(-t/r)-\omega_v(0)\bigr]\,dt
       +O(r^{-3}),\qquad r>3.
\end{equation}
In particular,
\begin{equation}\label{opt:tail-asymptotic}
 \lim_{r\to\infty}r^2\log r\,\gamma(re_1)
 =\kappa a_*.
\end{equation}
\end{lemma}

\begin{proof}
We give the approximation and pointwise identification explicitly.
Choose \(0\le\rho\in \mathscr{C}_c^\infty((-1,1))\) with \(\int\rho=1\).
For \(0<\delta<1/8\), set
\[
 \omega_{v,\delta}(\theta)=\int_{\R}\rho(s)\omega_v(\theta-\delta s)\,ds .
\]
Use this same smoothing for \(f,H\), with the periodized density
\(\rho_\delta(t)=\sum_{l\in\mathbb Z}\delta^{-1}\rho((t+2\pi l)/\delta)\)
integrated against \(dt\). Choose the mean of \(v_\delta\) to be
\(v_0\) and its angular kernel to be \(\omega_{v,\delta}\), and write
\(L_{v,\delta}(r,\theta)=r^{-2}\omega_{v,\delta}(\theta)\). In the
\(e^{2ij\theta}\) convention of \eqref{eq:angular-kernel},
the coefficient identity is
\[
 (v_\delta)_0=v_0,\qquad
 (v_\delta)_j=\widehat\rho(2j\delta)v_j\quad(j\ne0).
\]
Consequently
\[
 \|v_\delta-v\|_{\A_1}
 =\sum_{j\ne0}(1+|j|)
       |\widehat\rho(2j\delta)-1|\,|v_j|\longrightarrow0,
\]
by domination with \(2(1+|j|)|v_j|\).
Put \(\mathfrak S_\Omega=\sum_KK\|P_{2K}\|_{L^2(\mathbb S^1)}<\infty\).
The normalized-block estimate gives, for every \(w\in\A_1\),
\[
 \|w(D)F\|_{L^\infty}
 \le C_{P_2}\mathfrak S_\Omega\|w\|_{\A_1}.
\]
It follows that
\[
 \|v_\delta(D)F-\gamma\|_{L^\infty}
 \le C_{P_2}\mathfrak S_\Omega\|v_\delta-v\|_{\A_1}\longrightarrow0.
\]
The Banach algebra inequality gives
\[
 \|v_\delta\mu-1\|_{\A_1}
 \le\|\mu\|_{\A_1}\|v_\delta-v\|_{\A_1}\longrightarrow0.
\]
By \eqref{eq:angular-kernel}, for \(|x|\ge3\),
\[
 |(v_\delta\mu)(D)\delta_0(x)|
 \le\frac1{\pi|x|^2}\|v_\delta\mu-1\|_{\A_1}\longrightarrow0
\]
uniformly; the scalar delta term has no effect there.
Since \(\beta=F-U\delta_0\), it follows that
\begin{equation}\label{opt:pointwise-identification}
 v_\delta(D)\beta(x)\longrightarrow\gamma(x)
 \quad\hbox{uniformly for }|x|\ge3.
\end{equation}
In particular this identifies the values on the axis, not just the
equivalence class of a distribution.

The estimates in \eqref{opt:inverse-decomposition-used} persist
uniformly under mollification. To check the only weighted derivative
bound on \(|t|\le1/2\), if \(|t|\ge2\delta\), average
\(|f'(t-s)|\le C/|t|\). If \(|t|\le2\delta\), use instead
\[
 |f_\delta'(t)|
 \le\|f\|_{L^\infty(\mathbb S^1)}\|\rho_\delta'\|_{L^1(-\pi,\pi)}
 \le C\delta^{-1}\|f\|_{L^\infty(\mathbb S^1)}.
\]
Thus \(|t f_\delta'(t)|\le C\) in both cases.
Mollification does not increase the \(\mathscr{C}^{0,1/2}\) seminorm of \(H\).

For \(|y|\le1\), put
\[
 t=-y_2/r,\qquad
 \vartheta=-\arctan\frac{y_2}{r-y_1}.
\]
Put \(z=y_2/(r-y_1)\). If \(t\ne0\), then
\[
 \frac{\vartheta}{t}
 =\frac r{r-y_1}\frac{\arctan z}{z}>0,\qquad |z|<\frac12.
\]
Using \(\arctan z/z=1+O(z^2)\), we obtain
\[
 \begin{aligned}
 \bigg|\log \bigg|\frac{\vartheta}{t} \bigg| \bigg|
 &\le C \bigg(\frac{|y_1|}{r}+\frac{|y_2|^2}{r^2} \bigg)
 \le C|y|/r,\\
 |\vartheta-t|
 &\le C\left(\frac{|y_1y_2|}{r^2}
             +\frac{|y_2|^3}{r^3}\right)
 \le C|y|^2/r^2.
 \end{aligned}
\]
If \(t=0\), both angles vanish.
The weighted derivative estimate for \(f_\delta\) and the
half-H\"older estimate for \(H_\delta\) yield
\[
 |\omega_{v,\delta}(\vartheta)-\omega_{v,\delta}(t)|
 \le C|y|/r.
\]
Furthermore,
\[
 \left|\frac{r^2}{|re_1-y|^2}-1\right|
 =\frac{|2ry_1-|y|^2|}{|re_1-y|^2}\le C|y|/r.
\]
Consequently
\[
 E_{r,\delta}(y)
 :=r^2L_{v,\delta}(re_1-y)-\omega_{v,\delta}(-y_2/r)
\]
satisfies, uniformly in \(\delta\),
\begin{equation}\label{opt:replacement-error}
 E_{r,\delta}(0)=0,\qquad
 |E_{r,\delta}(y)|\le C|y|/r.
\end{equation}
Using \eqref{opt:beta-explicit}, the pairing with this error is
absolutely convergent and bounded by
\[
 \begin{split}
 |\langle\beta,E_{r,\delta}\rangle|
 &\le \frac Cr\left[
 \|F\|_{L^1(B)}
 +\|\omega_U\|_{L^1(\mathbb S^1)}
       \int_0^1 ds\right]
 \le C/r.
 \end{split}
\]
For each smooth approximant, the usual off-support convolution
formula and Lemma~\ref{opt:projection} therefore give
\[
 v_\delta(D)\beta(re_1)
 =r^{-2}\left[
  \int\eta(t)\omega_{v,\delta}(-t/r)\,dt
  -a_*\omega_{v,\delta}(0)\right]+O(r^{-3}),
\]
where the error is independent of \(\delta\).
Pass to the limit using uniform convergence of the angular kernels,
\eqref{opt:pointwise-identification}, and \(\int\eta=a_*\).
This proves \eqref{opt:tail-formula}.

For fixed \(0<|t|\le1\), \eqref{opt:inverse-cusp-used} gives
\[
 \log r\,[\omega_v(-t/r)-\omega_v(0)]
 \longrightarrow\kappa.
\]
The same expression is bounded uniformly in \(r>3\) and
\(0<|t|\le1\), because
\[
 \frac{\log r}{\log(er/|t|)}\le1.
\]
Since \(\eta\in L^1\) and \(t=0\) is a null set, dominated convergence
yields
\[
 \log r\int\eta(t)
 [\omega_v(-t/r)-\omega_v(0)]\,dt
 \longrightarrow\kappa\int\eta=\kappa a_*.
\]
Finally \(r^{-1}\log r\to0\), so the error in
\eqref{opt:tail-formula} disappears after multiplication by
\(r^2\log r\).
\end{proof}

In the present construction \(a_*=\mu(0)=\mu(\pi/2)\), and the
inverse-cusp coefficient is
\(\kappa=\varepsilon/(4\pi a_*^2)\).
Thus the nonzero tail constant is
\[
 \lim_{r\to\infty}r^2\log r\,\gamma(re_1)
 =\frac{\varepsilon}{4\pi a_*}.
\]

\begin{proof}[Completion of Proposition~\ref{prop:C}]
The derivative series of $\sum_{\text{odd } k \ge 3} \frac{\sin(2k\theta)}{k^2(\log k)^2}$ converges uniformly,
so \(\Omega\in \mathscr{C}^1\). The quotient is \(a=\mu=1+\varepsilon u\), and
\(\varepsilon\|u\|_{\A_1}<1/50\) proves both nonvanishing and weighted
Wiener invertibility. The harmonic degree sum is
\[
 \sum_KK\|P_{2K}\|_{L^2(\mathbb S^1)}
 =\sqrt\pi \bigg(1+\varepsilon
   \sum_{\substack{K\ge3\\K\ {\rm odd}}}
       \frac1{K(\log K)^2} \bigg)<\infty.
\]
Lemma~\ref{lem:one-degree-maximal} proves the relative \(L^2\) estimate.
The construction in Subsection~\ref{sec:example-correction} gives
\(\gamma\in L^2\cap L^\infty\), \(\widehat\gamma\in L^\infty\), and the
exact truncation identity. Its uniform Beurling expansion gives a
continuous representative on \(\{|x|>1\}\).
Finally, \eqref{cusp-inverse-limit} and Lemma~\ref{opt:tail} give
\[
 \lim_{r\to\infty}r^2\log r\,\gamma(re_1)
 =\frac{\varepsilon}{4\pi\mu(0)^2}\mu(\pi/2)
 =\frac{\varepsilon}{4\pi\mu(0)}>0,
\]
since \(\mu\) has period \(\pi/2\). This completes the proposition.
\end{proof}

\begin{remark}\label{rem:angular-integrability}
The decay on one ray in \eqref{eq:main-tail} does not imply that
\(\gamma\notin L^1\). In fact, for this example,
\[
 \int_0^{2\pi}|\gamma(re^{i\theta})|\,d\theta\le Cr^{-5/2},
 \qquad r\ge 10 .
\]
To see this, use the smooth \(v_\delta\) from Lemma~\ref{opt:tail}.
Let \(Z=(\pi/2)\mathbb Z\), \(0<|y|\le1\), \(h=|y|/r\) and
\(\theta_y=\arg(re^{i\theta}-y)\), with the closest choice to
\(\theta\). Then \(|\theta_y-\theta|\le 2h\).
The bounds in \eqref{opt:inverse-decomposition-used} and their
mollified versions give
\(
 |f_\delta'(\theta)|\le C/\operatorname{dist}(\theta,Z)
\)
off \(Z\), using the uniform \(\mathscr{C}^1\) bound away from the axes.
On the arcs at distance at most \(4h\) from \(Z\) use boundedness,
and elsewhere integrate the derivative bound. Thus
\[
 \int_0^{2\pi}|f_\delta(\theta_y)-f_\delta(\theta)|\,d\theta
 \le C h+C h\int_{4h}^1\frac{ds}{s}
 \le C h^{1/2}.
\]
The half-H\"older part contributes at most \(Ch^{1/2}\), and the
relative radial error is \(O(h)\). It follows that
\[
 \int_0^{2\pi}|L_{v,\delta}(re^{i\theta}-y)
                -L_{v,\delta}(re^{i\theta})|\,d\theta
 \le C r^{-5/2}|y|^{1/2}.
\]
Subtract the constant using the zero mass of \(\beta\). The integral
of the absolute value of \(v_\delta(D)\beta\) over the angular
variable is then bounded by
\[
 Cr^{-5/2}\int_B (|F(y)|+|L_U(y)|)|y|^{1/2}\,dy\le C' r^{-5/2}.
\]
Pass to the limit by \eqref{opt:pointwise-identification}. Polar
integration and local boundedness give \(\gamma\in L^1(\R^2)\).
Nevertheless, \eqref{eq:main-tail} and continuity on the exterior
exclude an integrable radial \emph{decreasing} majorant: on
\(2^{j-1}<r<2^j\) such a majorant would be at least
\(|\gamma(2^je_1)|\) almost everywhere for all large \(j\).
\end{remark}

\section{Construction of the higher-dimensional examples}
\label{sec:proof-D}\label{section-nonge3}

\subsection{Choice of the multiplier}
\label{hn-homogeneous-model}

Throughout Sections~\ref{sec:proof-D}--\ref{sec:proof-F}, fix \(n\ge3\),
\(d=n-1\), an integer \(M\ge0\), and \(0<\alpha<1\). Let \(D\) be
any even integer satisfying
\begin{equation}\label{hn-D-choice}
 D\ge M+n+4.
\end{equation}
For
\(\xi=(\xi',\xi_n)\in\mathbb R^d\times\mathbb R\), set
\[
 P_D(\xi')=\Re[(\xi_1+i\xi_2)^D]
\]
and prescribe the degree-zero multiplier
\begin{equation}\label{hn-model-multiplier}
 m_{n,D,\alpha}(\xi)
 =P_D(\xi')|\xi'|^{-\alpha}|\xi|^{\alpha-D}.
\end{equation}
In polar coordinates $\theta=(\sin\delta\,\omega,\cos\delta)$ and $\omega\in\mathbb S^{d-1}$,
this becomes
\begin{equation}\label{hn-model-polar}
 m_{n,D,\alpha}(\theta)
 =(\sin\delta)^\beta Y_D(\omega),
 \qquad
 \beta=D-\alpha,\quad
 Y_D=P_D|_{\mathbb S^{d-1}}.
\end{equation}
The value at the two poles is defined by continuity to be zero,
since \(|m_{n,D,\alpha}(\theta)|\le(\sin\delta)^\beta\).
The only nonsmooth points are the north and south poles.

\subsection{Spherical reconstruction}\label{hn-spherical-reconstruction}

Put
\begin{equation}\label{hn-lambda}
 \lambda=D+\frac{n-2}{2}.
\end{equation}
The branching rule from \(\mathbb S^{n-1}\) to \(\mathbb S^{n-2}\) gives
the solid harmonics
\begin{equation}\label{hn-branching-harmonics}
 H_{D+2\ell}^{(n)}(x)
 =P_D(x')|x|^{2\ell}
 C_{2\ell}^{\lambda}(x_n/|x|),
 \qquad \ell\ge0.
\end{equation}
To verify the degree directly, write \(t=\cos\delta\) and
\(Y_D=P_D|_{\mathbb S^{d-1}}\), so
\(-\Delta_{\mathbb S^{d-1}}Y_D=D(D+d-2)Y_D\).
For a polynomial \(C\), the polar-coordinate formula for the spherical
Laplacian gives
\begin{align*}
 &\Delta_{\mathbb S^d}\bigl[(\sin\delta)^D Y_D(\omega)C(\cos\delta)\bigr]\\
 &\quad=(\sin\delta)^D Y_D(\omega)
 \bigl[(1-t^2)C''(t)-(2D+d)tC'(t)-D(D+d-1)C(t)\bigr].
\end{align*}
For \(C=C_q^\lambda\), the Gegenbauer equation is
\[
 (1-t^2)C''-(2\lambda+1)tC'+q(q+2\lambda)C=0.
\]
Since \(2\lambda+1=2D+d\), the eigenvalue is
\[
 -D(D+d-1)-q(q+2\lambda)=-(D+q)(D+q+n-2).
\]
Taking \(q=2\ell\) verifies the asserted harmonic degree.
Distinct degrees are orthogonal on \(\mathbb S^{n-1}\).  Expanding
\((1-t^2)^{-\alpha/2}\) in the corresponding Gegenbauer space gives
\begin{equation}\label{hn-harmonic-expansion}
 m_{n,D,\alpha}
 =\sum_{\ell=0}^{\infty}
 a_{2\ell}^{(n)}(\alpha)
 H_{D+2\ell}^{(n)}|_{\mathbb S^{n-1}}.
\end{equation}
More generally, put \(\nu=\lambda-w/2\).
Initially assume \(\Re w<2\lambda+1\), so that \(\Re\nu>-1/2\).
The Gamma identities below are understood by analytic continuation at
removable singularities.  The beta moment
\begin{equation}\label{hn-Gegenbauer-beta-moment}
 \int_{-1}^1(1-t^2)^{\nu-1/2}C_{2\ell}^{\lambda}(t)\,dt
 =
 B\left(\frac12,\nu+\frac12\right)
 \frac{(\lambda)_\ell(w/2)_\ell}
 {\ell!(\nu+1)_\ell}
\end{equation}
can be checked by the terminating hypergeometric identity
\[
 C_{2\ell}^{\lambda}(t)
 =(-1)^\ell\frac{(\lambda)_\ell}{\ell!}
 {}_2F_1(-\ell,\lambda+\ell;1/2;t^2).
\]
Termwise integration uses
\[
 \int_{-1}^1t^{2j}(1-t^2)^{\nu-1/2}\,dt
 =B(1/2,\nu+1/2)\frac{(1/2)_j}{(\nu+1)_j}.
\]
The resulting finite sum is evaluated by Chu--Vandermonde
\cite[(15.4.24)]{DLMF}:
\[
 {}_2F_1(-\ell,\lambda+\ell;\nu+1;1)
 =\frac{(\nu+1-\lambda-\ell)_\ell}{(\nu+1)_\ell}
 =(-1)^\ell\frac{(w/2)_\ell}{(\nu+1)_\ell}.
\]  Dividing by the exact norm
\begin{equation}\label{hn-Gegenbauer-norm}
 h_{2\ell}^{\lambda}
 =\pi2^{1-2\lambda}
 \frac{\Gamma(2\ell+2\lambda)}{(2\ell)!(2\ell+\lambda)\Gamma(\lambda)^2}
\end{equation}
and applying the Gamma duplication formula gives
\begin{align}
 a_{2\ell}^{(n)}(w)
 &=c_{D,n}(w)(2\ell+\lambda)
 \frac{\Gamma(\ell+1/2)\Gamma(\ell+w/2)}{\Gamma(\ell+\lambda+1/2)
  \Gamma(\ell+\lambda+1-w/2)},                    \label{hn-complex-coefficients}\\
 c_{D,n}(w)
 &=\frac{\Gamma(\lambda)}{\sqrt\pi}
 \frac{\Gamma(\lambda+1/2-w/2)}{\Gamma(w/2)}.                              \label{hn-complex-constant}
\end{align}
The norm formula and the needed Gegenbauer asymptotics may also be found in
\cite[Chapters~IV and VIII]{Szego}.
In particular,
\begin{equation}\label{hn-coefficient-asymptotic}
 a_{2\ell}^{(n)}(\alpha)>0,\qquad
 a_{2\ell}^{(n)}(\alpha)
 \asymp_{n,D,\alpha}
 (1+\ell)^{\alpha-2D-n+2}.
\end{equation}
The underlying Gegenbauer expansion is valid in the weighted space
\(L^2((-1,1),(1-t^2)^{\lambda-1/2}\,dt)\), since
\[
 \int_{-1}^1|(1-t^2)^{-\alpha/2}|^2
          (1-t^2)^{\lambda-1/2}\,dt
 =\int_{-1}^1(1-t^2)^{\lambda-1/2-\alpha}\,dt<\infty.
\]
On each compact subinterval of \((-1,1)\), the Jacobi estimate used below
gives \(|C_q^\lambda(t)|\le C(1+q)^{\lambda-1}\).  Thus
\[
 \sum_{q\ {\rm even}}|a_q^{(n)}(\alpha)C_q^\lambda(t)|
 \le C\sum_{q\ {\rm even}}(1+q)^{\alpha-\lambda-1}<\infty
\]
uniformly there.  The weighted \(L^2\) identity consequently holds
pointwise throughout \((-1,1)\). The same argument holds for
\(w=\alpha+i\sigma\), \(|\sigma|\le1\): the modulus of the expanded
function is unchanged and Stirling's estimate on compact parameter
sets gives
\[
 \sup_{|\sigma|\le1}|a_{2\ell}^{(n)}(\alpha+i\sigma)|
 \le C(1+\ell)^{\alpha-2\lambda}.
\]
Thus the complex reconstruction used in
\eqref{hn-E-exact-cancellation} is pointwise valid at every interior \(t\).

With the Fourier convention \(\widehat f(\xi)=\int e^{-ix\cdot\xi}f(x)\,dx\),
the exact higher-Riesz multiplier constant is
\[
 \gamma_k^{(n)}=(-i)^k\pi^{n/2}
 \frac{\Gamma(k/2)}{\Gamma((k+n)/2)},
 \qquad |\gamma_k^{(n)}|\asymp_n(1+k)^{-n/2}.
\]
In particular \(\gamma_{2K}^{(2)}=(-1)^K\pi/K\), consistently with
\eqref{eq:normalization}.  All degrees used below are positive and even, so
these constants are real and nonzero.
Define
\begin{equation}\label{hn-explicit-Omega}
 \boxed{\quad
 \Omega_{n,D,\alpha}
 =\sum_{\ell=0}^{\infty}
 \frac{a_{2\ell}^{(n)}(\alpha)}
      {\gamma_{D+2\ell}^{(n)}}
 H_{D+2\ell}^{(n)}|_{\mathbb S^{n-1}}.
 \quad}
\end{equation}

\begin{proposition}
\label{hn-Omega-regularity}
The series \eqref{hn-explicit-Omega} defines a real, even, mean-zero
function in \(\mathscr{C}^m(\mathbb S^{n-1})\), and its singular-integral multiplier
is \eqref{hn-model-multiplier}.
\end{proposition}

\begin{proof}
In the polar chart \(\theta=(y,\sqrt{1-|y|^2})\), the multiplier is exactly
\(F(y)=P_D(y)|y|^{-\alpha}\), homogeneous of degree \(\beta=D-\alpha\).
Choose a smooth annular cutoff \(\chi\) giving a dyadic partition near
\(y=0\), and put \(F_0(y)=\chi(y)F(y)\).  Up to a smooth term, the
localized multiplier is
\[
 \sum_{j\ge0}F_j(y),\qquad
 F_j(y)=\chi(2^jy)F(y)=2^{-j\beta}F_0(2^jy).
\]
For \(s\ge0\), the Fourier scaling formula gives
\begin{align*}
 \|F_j\|_{H^s(\mathbb R^d)}^2
 =2^{-2j\beta-jd}
 \int_{\mathbb R^d}(1+2^{2j}|\zeta|^2)^s
 |\widehat{F_0}(\zeta)|^2\,d\zeta\,(2\pi)^{-d}
 \le C_s2^{-2j(\beta+d/2-s)}.
\end{align*}
Consequently,
\[
 \sum_{j\ge0}\|F_j\|_{H^s}
 \le C_s\sum_{j\ge0}2^{-j(\beta+d/2-s)}<\infty
 \qquad(s<\beta+d/2).
\]
The south-pole chart has the same calculation, while the multiplier is
smooth elsewhere.  Negative \(s\) follow from the \(s=0\) case.  Thus
\begin{equation}\label{hn-m-Sobolev}
 m_{n,D,\alpha}\in H^s(\mathbb S^{n-1})
 \qquad\text{for every }s<\beta+\frac d2.
\end{equation}
If \(m_k\) and \(\Omega_k\) denote corresponding degree-\(k\) components,
then \(\Omega_k=(\gamma_k^{(n)})^{-1}m_k\) and
\[
 \sum_k(1+k^2)^r\|\Omega_k\|_{L^2(\mathbb S^{n-1})}^2
 \lesssim_n
 \sum_k(1+k^2)^{r+n/2}\|m_k\|_{L^2(\mathbb S^{n-1})}^2,
\]
because \(|\gamma_k^{(n)}|^{-2}\lesssim_n(1+k)^n\).  Thus passing from
the multiplier to the angular kernel loses exactly \(n/2\) Sobolev
derivatives. Choose \(0<\varepsilon<\beta-M-n/2\), possible by
\eqref{hn-D-choice}. By Sobolev embedding on the \(d\)-dimensional
sphere, to obtain \(\mathscr{C}^M\) it suffices to prove
\[
 \Omega_{n,D,\alpha}
 \in H^{M+d/2+\varepsilon}(\mathbb S^{n-1}).
\]
This follows from \eqref{hn-m-Sobolev} precisely when $\beta>M+\frac n2+\varepsilon$, which is ensured by \eqref{hn-D-choice}. In particular, with
\(r=M+d/2+\varepsilon\) and
\(\Omega_{\le N}=\sum_{k\le N}\Omega_k\),
\[
 \|\Omega-\Omega_{\le N}\|_{\mathscr{C}^M}
 \le C\left(\sum_{k>N}(1+k^2)^r\|\Omega_k\|_{L^2(\mathbb S^{n-1})}^2\right)^{1/2}
 \longrightarrow0.
\]
Thus the explicitly specified harmonic series converges in \(\mathscr{C}^M\),
not only distributionally. All degrees \(D+2\ell\) are
positive and even, proving mean zero and evenness; the harmonics are real.
For every Schwartz test function \(\phi\), the corresponding
principal values converge in distributions, since
\[
 |\langle \pv(K-K_{\le N}),\phi\rangle|
 \le\|\Omega-\Omega_{\le N}\|_{L^\infty(\mathbb S^{n-1})}
 \int_{\R^n}\frac{|\phi(x)-\1_{\{|x|<1\}}\phi(0)|}{|x|^n}\,dx
 \longrightarrow0 .
\]
Here \(K_{\le N}\) is the homogeneous kernel of \(\Omega_{\le N}\).
The reconstructed multiplier sums converge in spherical \(L^2\),
hence in tempered distributions after homogeneous extension.
Finally, multiplying each term in \eqref{hn-explicit-Omega} by
\(\gamma_{D+2\ell}^{(n)}\) reconstructs
\eqref{hn-harmonic-expansion}.  Thus its multiplier is exactly
\eqref{hn-model-multiplier}.
\end{proof}

Proposition~\ref{hn-Omega-regularity} proves Proposition~\ref{prop:D}.

\section{The transverse limit of the multiplier quotient}
\label{sec:proof-E}
\subsection{The multiplier of the truncated operator}
\label{hn-transverse-section}

For \(k\ge1\), define the normalized sharp-truncation profile
\begin{equation}\label{hn-tau}
 \tau_k^{(n)}(\rho)
 =
 \frac{\displaystyle\int_\rho^\infty
 J_{k+n/2-1}(s)s^{-n/2}\,ds}
 {\displaystyle I_{k,n}(0)},
 \qquad
 I_{k,n}(0)
 =2^{-n/2}\frac{\Gamma(k/2)}{\Gamma((k+n)/2)}.
\end{equation}
For a degree-\(k\) spherical harmonic \(Y_k\) and \(\rho=|\xi|>0\),
the plane-wave Funk--Hecke formula is
\[
 \int_{\mathbb S^{n-1}}e^{-is\theta\cdot u}Y_k(u)\,d\sigma(u)
 =(2\pi)^{n/2}(-i)^ks^{1-n/2}J_{k+n/2-1}(s)Y_k(\theta).
\]
Integrate with \(s=r\rho\), \(1<r<L\), against \(dr/r\) and let
\(L\to\infty\). The kernels converge in \(L^2\), and the radial
integrals converge absolutely for \(\rho>0\). Since
\((2\pi)^{n/2}(-i)^k I_{k,n}(0)=\gamma_k^{(n)}\), the multiplier of
the unit truncation of this harmonic is
\(\gamma_k^{(n)}Y_k(\xi/\rho)\tau_k^{(n)}(\rho)\); see also
\cite[Proposition~2.1]{KKW}. With \(t=\xi_n/\rho\) this gives the
quotient of the unit truncation multiplier by \eqref{hn-model-multiplier}:
\begin{equation}\label{hn-exact-quotient}
 a_{n,D,\alpha}(\rho,t)
 =(1-t^2)^{\alpha/2}
 \sum_{\ell=0}^{\infty}
 a_{2\ell}^{(n)}(\alpha)
 \tau_{D+2\ell}^{(n)}(\rho)
 C_{2\ell}^{\lambda}(t).
\end{equation}
This is the literal quotient where \(P_D(\xi')\ne0\).  The right-hand
side gives its extension across the other zeros of \(P_D\) with
\(-1<t<1\); its absolute local convergence follows from the preceding
coefficient estimate and the contraction bound proved below.
To identify the series with the actual sharp truncation, let
\(\Omega_N\) be the finite partial sum of \eqref{hn-explicit-Omega}.
Polar coordinates give the exact convergence
\[
 \bigl\|\1_{\{|x|>1\}}|x|^{-n}
   [\Omega_N(x/|x|)-\Omega(x/|x|)]\bigr\|_{L^2}^2
 =\frac1n\|\Omega_N-\Omega\|_{L^2(\mathbb S^{n-1})}^2
 \longrightarrow0.
\]
Plancherel's theorem identifies the limit of the truncated multipliers
in \(L^2\). On compact sets away from the polar axis, the series on the
right of \eqref{hn-exact-quotient} converges uniformly by the stated
coefficient bound and the contraction estimate. Multiplying it by
\(m_{n,D,\alpha}\) therefore gives the same \(L^2\) limit locally.
This proves the asserted identification wherever \(m_{n,D,\alpha}\ne0\),
and provides the displayed representative of the quotient.

\subsection{The transverse Bessel profile}
\begin{proposition}
\label{hn-transverse-limit}
For \(u>0\),
\begin{equation}\label{hn-polar-transverse-limit}
 \lim_{\rho\to\infty}
 a_{n,D,\alpha}\left(\rho,\cos\frac u\rho\right)
 =A_{n,D,\alpha}(u),
\end{equation}
where
\begin{align}
 A_{n,D,\alpha}(u)
 &=
 \frac{\displaystyle\int_u^\infty
 v^{\alpha-D-d/2}J_{D+d/2-1}(v)\,dv}{c_{n,D,\alpha}^{\rm B}},                        \label{hn-A-profile}\\
 c_{n,D,\alpha}^{\rm B}
 &=2^{\alpha-D-d/2}
 \frac{\Gamma(\alpha/2)}{\Gamma(D+d/2-\alpha/2)}.                        \label{hn-B-constant}
\end{align}
Equivalently, for fixed \(\eta\in\mathbb R^d\),
\begin{equation}\label{hn-cartesian-transverse-limit}
 a_{n,D,\alpha}(\eta,R)
 \longrightarrow A_{n,D,\alpha}(|\eta|)
 \qquad(R\to+\infty).
\end{equation}
The limit is nonconstant; more precisely,
\begin{equation}\label{hn-A-origin}
 A_{n,D,\alpha}(u)
 =1-c_{n,D,\alpha}u^\alpha+O(u^{\alpha+2}),
 \qquad c_{n,D,\alpha}>0.
\end{equation}
\end{proposition}

\begin{proof}
Put \(\nu=\lambda-\tfrac12=D+d/2-1\), and write \(q=2\ell\).
Besides the asymptotic formula \eqref{hn-coefficient-asymptotic}, the
Gamma quotient in \eqref{hn-complex-coefficients} gives the global bound
\begin{equation}\label{hn-a-global-bound}
 |a_q^{(n)}(\alpha)|
 \le C_{n,D,\alpha}(1+q)^{\alpha-2\lambda}.
\end{equation}
The Jacobi estimate in \cite[Theorem~7.32.2]{Szego}, together with the
identity between Gegenbauer and Jacobi polynomials, gives
\begin{equation}\label{hn-Gegenbauer-global-bound}
 |C_q^\lambda(\cos\vartheta)|
 \le C_\lambda(1+q)^{2\lambda-1}
       (1+q\vartheta)^{-\lambda},
 \qquad 0<\vartheta\le\frac{\pi}{2}.
\end{equation}
Indeed,
\[
 C_q^\lambda(x)
 =\frac{(2\lambda)_q}{(\lambda+1/2)_q}
 P_q^{(\lambda-1/2,\lambda-1/2)}(x),
\]
the prefactor is \(O((1+q)^{\lambda-1/2})\), and the cited Jacobi
estimate is
\[
 |P_q^{(\lambda-1/2,\lambda-1/2)}(\cos\vartheta)|
 \le C_\lambda(1+q)^{-1/2}
 (\vartheta+(1+q)^{-1})^{-\lambda}
\]
on \(0<\vartheta\le\pi/2\).

With the Fourier convention used in \cite{KKW}, Proposition~2.1 there and
\eqref{hn-tau} give the exact identity
\[
 \tau_k^{(n)}(\rho)=m_k\!\left(\frac{\rho}{2\pi}\right),
\]
where \(m_k(|\xi|)=\widehat b_k(\xi)\) is the radial multiplier of the
factorization kernel for the degree-\(k\) Riesz transform on
\(\mathbb R^n\).  Theorem~1.3 of \cite{KKW} therefore gives the decisive
global contraction bound
\begin{equation}\label{hn-tau-contraction}
 |\tau_k^{(n)}(\rho)|\le1
 \qquad(k\ge1,\ \rho\ge0).
\end{equation}
This removes the need for a separate majorant in the Airy transition
region.

Fix \(u>0\), set \(\vartheta=u/\rho\), and first take \(\rho\) so large
that \(\vartheta\le\pi/2\).  For \(q\ge1\),
\eqref{hn-a-global-bound}--\eqref{hn-tau-contraction} imply
\begin{align}  \label{hn-Riemann-majorant}
 &(\sin\vartheta)^\alpha
 |a_q^{(n)}(\alpha)C_q^\lambda(\cos\vartheta)
 \tau_{D+q}^{(n)}(\rho)| 
 \\ \notag
 &\qquad\le
 C\vartheta^\alpha q^{\alpha-1}
 (1+q\vartheta)^{-\lambda}
  \\ \notag
 &\qquad=
 \frac C\rho\,u^\alpha
 \left(\frac q\rho\right)^{\alpha-1}
 \left(1+u\frac q\rho\right)^{-\lambda}.
\end{align}
The function
\[
 \Phi_u(s)=u^\alpha s^{\alpha-1}(1+us)^{-\lambda}
\]
is integrable on \((0,\infty)\): at zero this uses \(\alpha>0\), and at
infinity it uses \(\lambda>\alpha\).  Moreover, uniformly in \(\rho\),
\begin{align}
 \frac1\rho\sum_{\substack{1\le q\le\varepsilon\rho\\q\ {\rm even}}}
 \Phi_u(q/\rho)&\le C_u\varepsilon^\alpha,          \label{hn-small-s-tail}\\
 \frac1\rho\sum_{\substack{q\ge L\rho\\q\ {\rm even}}}
 \Phi_u(q/\rho)&\le C_uL^{\alpha-\lambda}.          \label{hn-large-s-tail}
\end{align}
The \(q=0\) summand is \(O(\rho^{-\alpha})\) and hence tends to zero.
For the global estimate, the \(q=0\) summand has absolute value at most
\(a_0^{(n)}(\alpha)\), by \eqref{hn-tau-contraction}.
The same estimates, now summed before taking a limit, also give the
global bound
\begin{equation}\label{hn-uniform-quotient-bound}
 \sup_{\rho\ge0,\,-1<t<1}
 |a_{n,D,\alpha}(\rho,t)|\le C_{n,D,\alpha}.
\end{equation}
Indeed, with \(t=\cos\vartheta\) and
\(0<\vartheta\le\pi/2\),
\[
 (\sin\vartheta)^\alpha
 \sum_{q\ge1}q^{\alpha-1}(1+q\vartheta)^{-\lambda}
 \le
 C\vartheta^\alpha
 \int_0^\infty s^{\alpha-1}(1+s\vartheta)^{-\lambda}\,ds
 \le C;
\]
the evenness of the Gegenbauer degrees treats
\(\pi/2<\vartheta<\pi\).  We choose the representative
\(a_{n,D,\alpha}(\rho,\pm1)=1\).
This is the continuous extension for every fixed \(\rho\).  Indeed,
Poisson's bound and \eqref{hn-tau} give
\[
 |1-\tau_k^{(n)}(\rho)|
 \le (\rho/2)^k
 \frac{\Gamma((k+n)/2)}
      {\Gamma(k+n/2)\Gamma(k/2+1)}.
\]
The right side decays faster than every inverse power of \(k\) for fixed
\(\rho\).  Since
\[
 |a_q^{(n)}(\alpha)C_q^\lambda(t)|\lesssim(1+q)^{\alpha-1},
\]
the sum
\[
 \sum_{q\ {\rm even}}a_q^{(n)}(\alpha)
   \bigl(\tau_{D+q}^{(n)}(\rho)-1\bigr)C_q^\lambda(t)
\]
converges uniformly for \(-1\le t\le1\).
Multiplication by \((1-t^2)^{\alpha/2}\) shows that \(a(\rho,t)-1\to0\)
as \(t\to\pm1\).  With \(A(0)=1\), the Cartesian limit now holds also
at \(\eta=0\).

As \(\rho\to\infty\) with \((D+q)/\rho\to s\ne1\), we claim that
\begin{equation}\label{hn-tau-step-rigorous}
 \tau_{D+q}^{(n)}(\rho)\longrightarrow\mathbf1_{\{s>1\}}.
\end{equation}
Write \(\kappa=k+n/2-1\).  We prove the estimates away from the turning
point with constants independent of \(k\).  For \(v\ge(1+c)\kappa\),
\begin{equation}\label{hn-Bessel-away-derivative}
 |J_\kappa(v)|+|J'_\kappa(v)|\le C_c v^{-1/2}.
\end{equation}
Here is a direct justification of the uniformity.  Schlaefli's formula
\cite[(10.9.6)]{DLMF} reads
\[
 J_\kappa(v)=\frac1\pi\int_0^\pi
 \cos(\kappa t-v\sin t)\,dt
 -\frac{\sin(\pi\kappa)}\pi\int_0^\infty
 e^{-\kappa t-v\sinh t}\,dt.
\]
The phase \(\phi(t)=\kappa t-v\sin t\) has its unique stationary point
at \(t_0=\arccos(\kappa/v)\), separated from zero by a constant depending
only on \(c\).  Put
\(t_c=\tfrac12\arccos((1+c)^{-1})\).
On \([t_c,\pi-t_c]\),
\(\phi''(t)=v\sin t\ge v\sin t_c\); the second-derivative estimate
of van der Corput \cite[Chapter~VIII]{SteinHA} bounds the integral
by \(C_cv^{-1/2}\).  On each complementary endpoint
interval, \(\phi'\) is monotone and \(|\phi'|\ge c_cv\), giving
\(C_cv^{-1}\).  Differentiation in \(v\) inserts the smooth amplitude
\(\sin t\), of bounded total variation, so the same estimates apply.
Finally,
\[
 \int_0^\infty e^{-\kappa t-v\sinh t}\,dt\le v^{-1},
 \qquad
 \int_0^\infty\sinh t\,e^{-\kappa t-v\sinh t}\,dt\le v^{-2}.
\]
This proves \eqref{hn-Bessel-away-derivative}.

Suppose \(\rho\ge(1+c)\kappa\), and set
\[
 h(v)=\frac{v^{-n/2}}{1-\kappa^2/v^2},\qquad v\ge\rho.
\]
Bessel's equation and one integration by parts imply
\begin{align*}
 \int_\rho^\infty v^{-n/2}J_\kappa(v)\,dv
 &=-\int_\rho^\infty h(v)
       \bigl(J''_\kappa(v)+v^{-1}J'_\kappa(v)\bigr)\,dv\\
 &=h(\rho)J'_\kappa(\rho)
   +\int_\rho^\infty\bigl(h'(v)-h(v)/v\bigr)J'_\kappa(v)\,dv.
\end{align*}
The boundary term at infinity vanishes by
\eqref{hn-Bessel-away-derivative}.  Since
\[
 |h(v)|\le C_cv^{-n/2},\qquad
 |h'(v)-h(v)/v|\le C_cv^{-n/2-1},
\]
we obtain
\begin{equation}\label{hn-Bessel-oscillatory-tail}
 \left|\int_\rho^\infty v^{-n/2}J_\kappa(v)\,dv\right|
 \le C_c\left(\rho^{-(n+1)/2}
       +\int_\rho^\infty v^{-(n+3)/2}\,dv\right)
 \le C_c\rho^{-(n+1)/2}.
\end{equation}

For the other side, assume \(\rho\le(1-c)\kappa\).
Poisson's integral representation gives, for \(v\ge0\),
\[
 |J_\kappa(v)|\le\frac{(v/2)^\kappa}{\Gamma(\kappa+1)}.
\]
Therefore Stirling's formula gives
\[
 \int_0^{\kappa/2}v^{-n/2}|J_\kappa(v)|\,dv
 \le\frac{2^{-\kappa}(\kappa/2)^{\kappa+1-n/2}}
 {(\kappa+1-n/2)\Gamma(\kappa+1)}
 \le C_n\kappa^{-(n+1)/2}(e/4)^\kappa.
\]
If \(\kappa/2<\rho\le(1-c)\kappa\), where \(0<c<1/2\),
we use Debye's expansion only at a fixed parameter. Indeed,
\[
 (vJ_\kappa'(v))'=(\kappa^2/v-v)J_\kappa(v).
\]
Both \(J_\kappa\) and \(J_\kappa'\) are positive near zero by the
power series. On any initial interval of positivity below \(\kappa\),
\(vJ_\kappa'\) is increasing, so neither \(J_\kappa'\) nor \(J_\kappa\)
can have a first zero there. Put
\(b_c=\operatorname{arcosh}((1-c)^{-1})>0\). By \cite[(10.19.3)]{DLMF},
\[
 0<J_\kappa(v)\le J_\kappa((1-c)\kappa)
 \le C_c\kappa^{-1/2}\exp[-\kappa(b_c-\tanh b_c)]
 \quad(0<v\le\rho).
\]
Hence, with \(c'_c=b_c-\tanh b_c>0\),
\[
 \int_{\kappa/2}^{\rho}v^{-n/2}|J_\kappa(v)|\,dv
 \le C_{n,c}\kappa^{(1-n)/2}e^{-c'_c\kappa}.
\]
These estimates and \(I_{k,n}(0)\asymp_n k^{-n/2}\) prove
\[
 1-\tau_k^{(n)}(\rho)=o(1)
 \quad\hbox{if }\rho\le(1-c)k,
 \qquad
 \tau_k^{(n)}(\rho)=O_c(k^{-1/2})
 \quad\hbox{if }\rho\ge(1+c)k.
\]
Replacing \(c\) by a smaller fixed constant absorbs the fixed shift
\(\kappa-k=n/2-1\).  This proves
\eqref{hn-tau-step-rigorous}, locally uniformly in \(k/\rho\ne1\).

The Mehler--Heine formula, locally uniformly for its bounded argument, is
\begin{equation}\label{hn-Mehler-Heine}
 q^{-(2\lambda-1)}
 C_q^\lambda(\cos(z/q))
 \longrightarrow
 \frac{\sqrt\pi\,2^{-\nu}}{\Gamma(\lambda)}
 z^{-\nu}J_\nu(z).
\end{equation}
Combining this with Stirling's formula for
\eqref{hn-complex-coefficients}, for \(q/\rho\to s>0\) one obtains
\begin{equation}\label{hn-summand-limit}
 \rho(\sin(u/\rho))^\alpha
 a_q^{(n)}(\alpha)C_q^\lambda(\cos(u/\rho))
 \longrightarrow
 C_{n,D,\alpha}\,
 u^{\alpha-\nu}s^{\alpha-\nu-1}J_\nu(su).
\end{equation}
On every compact \(s\)-interval in \((0,\infty)\setminus\{1\}\),
\eqref{hn-tau-step-rigorous} and \eqref{hn-summand-limit} are uniform.
For \(0<\varepsilon<1/2\), the omitted turning-point window satisfies
\[
 \frac1\rho\sum_{\substack{q\ge1,\ q\ {\rm even}\\
                     |q/\rho-1|<\varepsilon}}\Phi_u(q/\rho)
 \le C_u(\varepsilon+\rho^{-1}).
\]
Indeed \(\Phi_u\) is bounded on \([1/2,3/2]\), and that interval of
indices contains at most \(\varepsilon\rho+2\) even integers.  Thus one
first takes \(\rho\to\infty\) off this window and then
\(\varepsilon\downarrow0\).  Together with the small/large tails this
accounts for the whole sum.  All estimates are uniform for
\(u\in[u_0,u_1]\subset(0,\infty)\).
The Riemann-sum theorem there, followed by
\eqref{hn-small-s-tail}--\eqref{hn-large-s-tail}, proves
\[
 \lim_{\rho\to\infty}
 a_{n,D,\alpha}\left(\rho,\cos\frac u\rho\right)
 =
 C_0u^{\alpha-\nu}
 \int_1^\infty s^{\alpha-\nu-1}J_\nu(su)\,ds,
\]
where \(C_0\) includes the spacing \(2/\rho\) of the even indices.

It remains only to determine \(C_0\).  Repeating the same dominated
Riemann-sum argument with \(\tau_{D+q}^{(n)}\) replaced by \(1\), and using
the exact Gegenbauer expansion
\[
 (\sin\vartheta)^\alpha
 \sum_{\substack{q\ge0\\q\ {\rm even}}}
 a_q^{(n)}(\alpha)C_q^\lambda(\cos\vartheta)=1,
\]
gives
\[
 1=C_0u^{\alpha-\nu}
 \int_0^\infty s^{\alpha-\nu-1}J_\nu(su)\,ds
 =C_0\int_0^\infty v^{\alpha-\nu-1}J_\nu(v)\,dv.
\]
The last integral is absolutely convergent at both endpoints and equals
\[
 2^{\alpha-\nu-1}
 \frac{\Gamma(\alpha/2)}
 {\Gamma(\nu+1-\alpha/2)}
 =
 2^{\alpha-D-d/2}
 \frac{\Gamma(\alpha/2)}
 {\Gamma(D+d/2-\alpha/2)}
 =c_{n,D,\alpha}^{\rm B}
\]
by the Bessel Mellin formula \cite[(10.22.43)]{DLMF}.  Hence
\(C_0=(c_{n,D,\alpha}^{\rm B})^{-1}\), and the change of variables
\(v=su\) proves \eqref{hn-A-profile}.

The power series for \(J_\nu\) at zero gives
\eqref{hn-A-origin}, with the explicit positive coefficient
\[
 c_{n,D,\alpha}
 =\frac{1}{\alpha2^\nu\Gamma(\nu+1)c_{n,D,\alpha}^{\rm B}}
 =2^{-\alpha}
 \frac{\Gamma(\nu+1-\alpha/2)}
      {\Gamma(\nu+1)\Gamma(1+\alpha/2)}>0.
\]  Finally,
\(|(\eta,R)|=R+O(R^{-1})\) and
\(\delta=|\eta|/R+O(R^{-3})\), so
\eqref{hn-polar-transverse-limit} gives
\eqref{hn-cartesian-transverse-limit}.  The preceding estimates are
locally uniform for \(u\in(0,\infty)\).
\end{proof}

\subsection{Kernel and maximal estimates for the transverse profile}
We give an explicit Fourier-kernel estimate for the transverse profile.
Write \(A=A_{n,D,\alpha}\), set \(\nu=D+d/2-1\), and choose a radial
\(\chi\in \mathscr{C}_c^\infty(\mathbb R^d)\) equal to one near zero and supported
in \(\{|\eta|<1\}\).  The full Bessel power series gives
\[
 A(|\eta|)
 =\chi(\eta)\bigl(1-c_{n,D,\alpha}|\eta|^\alpha+R_0(\eta)\bigr)
  +(1-\chi(\eta))A(|\eta|),
\]
where
\begin{equation}\label{hn-profile-remainder-symbol}
 |\partial^\gamma R_0(\eta)|
 \le C_\gamma|\eta|^{\alpha+2-|\gamma|},
 \qquad 0<|\eta|<1.
\end{equation}
For clarity, a compactly supported symbol satisfying
\(|\partial^\gamma b(\eta)|\le C_\gamma|\eta|^{s-|\gamma|}\),
\(s>0\), has a dyadic decomposition \(b=\sum_{j\ge0}b_j\), up to one
smooth outer annulus, such that
\[
 \left|\mathcal F^{-1}b_j(x')\right|
 \le C_N2^{-j(d+s)}(1+2^{-j}|x'|)^{-N}.
\]
This follows by changing variables \(\eta=2^{-j}\zeta\) and integrating
by parts on a fixed annulus.  For \(R=|x'|\ge2\) and \(N>d+s\),
\begin{align*}
 \sum_{j\ge0}2^{-j(d+s)}(1+2^{-j}R)^{-N}
 &\le C_N\left[
 R^{-N}\sum_{2^j\le R}2^{j(N-d-s)}
 +\sum_{2^j>R}2^{-j(d+s)}\right]
 \le C_N R^{-d-s}.
\end{align*}
The same sum is bounded for \(R\le2\).  Applied with \(s=\alpha\) and
\(s=\alpha+2\), this proves the required decay of
\(\mathcal F^{-1}(\chi|\eta|^\alpha)\) and
\(\mathcal F^{-1}(\chi R_0)\).

For the high-frequency term set \(p=D+(d+1)/2-\alpha\).
By the fixed-order expansion \cite[(10.17.3)]{DLMF},
\[
 v^{\alpha-D-d/2}J_\nu(v)
 =\sqrt{2/\pi}\,v^{-p}\cos(v-\pi\nu/2-\pi/4)+O(v^{-p-1}).
\]
The bound
\(\big|\int_u^\infty v^{-p}e^{iv}\,dv\big|
 \le u^{-p}+p\int_u^\infty v^{-p-1}dv=2u^{-p}\)
gives the zeroth-order case of the following estimate:
for every integer \(j\ge0\),
\[
 |A^{(j)}(u)|\le C_j u^{-p},\qquad
 p=D+\frac{d+1}{2}-\alpha=D+\frac n2-\alpha,
 \qquad u\ge1.
\]
For \(j\ge1\) use \(2J_\nu'=J_{\nu-1}-J_{\nu+1}\) repeatedly
and apply the same fixed-order bounds after differentiating
\[
 A'(u)=-(c_{n,D,\alpha}^{\rm B})^{-1}
 u^{\alpha-D-d/2}J_{D+d/2-1}(u).
\]
Since \(p>d\), every Cartesian derivative of
\((1-\chi(\eta))A(|\eta|)\) is integrable.  Its inverse transform is
therefore \(O_N((1+|x'|)^{-N})\) for every \(N\), by integration by
parts.  The inverse transform of \(\chi\) is Schwartz.  Combining these
estimates proves
\begin{equation}\label{hn-transverse-kernel}
 \left|
 \mathcal F_{\mathbb R^d}^{-1}
 [A_{n,D,\alpha}(|\,\cdot\,|)](x')
 \right|
 \le C_{n,D,\alpha}(1+|x'|)^{-d-\alpha}.
\end{equation}
In particular the kernel \(k_A\) has an integrable radial decreasing
majorant.  More explicitly, its dilates satisfy
\begin{align*}
 |(k_A)_t*g(x',x_n)|
 &\le C\sum_{j\ge0}2^{-j\alpha}
 \frac{1}{(2^jt)^d}
 \int_{|y'|<2^jt}|g(x'-y',x_n)|\,dy'
 \le C M_{\mathbb R^d}(g(\,\cdot,x_n))(x'),
\end{align*}
with an immaterial adjustment of the first annulus.  The
\(d\)-dimensional maximal theorem and Fubini consequently give
\begin{equation}\label{hn-A-maximal}
 \left\|\sup_{t>0}
 |A_{n,D,\alpha}(t|D'|)g|\right\|_{L^2}
 \lesssim_{n,D,\alpha}\norm g_{L^2}.
\end{equation}

For completeness, \eqref{hn-exact-quotient} is even in
\(t=\xi_n/|\xi|\) and independent of the transverse direction.
On every nonpolar ray the series converges uniformly in \(\rho\)
by \eqref{hn-a-global-bound}--\eqref{hn-tau-contraction}, since the
majorant for fixed angle is \(O_\delta((1+q)^{\alpha-\lambda-1})\).
Each term is continuous in \(\rho\), and the sum at zero is one by
Gegenbauer reconstruction. On the polar axis \(a=1\) by definition.
Together with \eqref{hn-uniform-quotient-bound},
Proposition~\ref{hn-transverse-limit} and \eqref{hn-A-maximal}, this
completes the proof of Proposition~\ref{prop:E}.

\section{A uniform Mellin estimate}
\label{sec:proof-F}\label{hn-Mellin-section}
\subsection{The Mellin transform of the remainder}

Let \(\mathcal D=\rho\partial_\rho\). For
\(|\Re z|<\tfrac12\min(\alpha,n/2-1)\), set
\begin{align}
 \mathfrak b_{\ell}^{(n)}(z)
 &=
 \frac{\Gamma(\ell+D/2+z/2)}{\Gamma(\ell+D/2)}
 \frac{\Gamma(\ell+(D+n)/2)}{\Gamma(\ell+(D+n-z)/2)},                   \label{hn-bell}\\
 \mathcal G_{D,\alpha}^{(n)}(z,\delta)
 &=-2^z(\sin\delta)^\alpha
 \sum_{\ell=0}^{\infty}a_{2\ell}^{(n)}(\alpha)
 C_{2\ell}^{\lambda}(\cos\delta)
 \mathfrak b_{\ell}^{(n)}(z),                    \label{hn-G}\\
 \mathcal H_{D,\alpha}^{(n)}(z)
 &=-2^z
 \frac{\Gamma((\alpha+z)/2)}{\Gamma(\alpha/2)}
 \frac{\Gamma(D+d/2-\alpha/2)}{\Gamma(D+d/2-(\alpha+z)/2)},               \label{hn-H}\\
 \mathcal E_{D,\alpha}^{(n)}(z,\delta)
 &=\mathcal G_{D,\alpha}^{(n)}(z,\delta)
 -(\sin\delta)^{-z}
 \mathcal H_{D,\alpha}^{(n)}(z).                 \label{hn-E}
\end{align}
For
\[
 r_\delta^{(n)}(\rho)
 =a_{n,D,\alpha}(\rho,\cos\delta)
  -A_{n,D,\alpha}(\rho\sin\delta),
\]
put
\[
 \mathcal M f(z)=\int_0^\infty f(\rho)\rho^z\,\frac{d\rho}{\rho}.
\]
We justify the Mellin identity directly, including its logarithmic
endpoints.  Fix \(0<\delta\le\pi/2\), write \(k_\ell=D+2\ell\), and put
\[
 c_\ell(\delta)=(\sin\delta)^\alpha
 a_{2\ell}^{(n)}(\alpha)C_{2\ell}^{\lambda}(\cos\delta).
\]
The coefficient and Gegenbauer bounds give
\begin{equation}\label{hn-fixed-angle-summability}
 S_\delta:=\sum_{\ell\ge0}|c_\ell(\delta)|k_\ell^{n/2}
 \le C_\delta\sum_{\ell\ge0}(1+\ell)^{\alpha-D}<\infty,
 \qquad \sum_{\ell\ge0}c_\ell(\delta)=1.
\end{equation}
Here \(C_\delta\) is allowed to depend on \(\delta\); uniformity in
\(\delta\) will follow only from Proposition~\ref{hn-global-Mellin}.
For \(\nu=k+n/2-1>0\), Poisson's and Schl\"afli's representations
\cite[(10.9.4), (10.9.6)]{DLMF} imply
\[
 |J_\nu(s)|\le\frac{(s/2)^\nu}{\Gamma(\nu+1)}\quad(0<s\le1),
 \qquad
 |J_\nu(s)|\le1+\frac1{\pi\nu}\quad(s>0).
\]
Using \(I_{k,n}(0)^{-1}\lesssim_n k^{n/2}\) in
\eqref{hn-tau}, we obtain
\begin{align}
 |\mathcal D\tau_k^{(n)}(\rho)|
 +|\tau_k^{(n)}(\rho)-1|
 &\le C_n k^{n/2}\rho^k,
 &&0<\rho\le1,                                  \label{hn-tau-zero-elementary}\\
 |\mathcal D\tau_k^{(n)}(\rho)|
 +|\tau_k^{(n)}(\rho)|
 &\le C_n k^{n/2}\rho^{1-n/2},
 &&\rho\ge1.                                    \label{hn-tau-infinity-elementary}
\end{align}
Indeed,
\[
 \mathcal D\tau_k^{(n)}(\rho)
 =-I_{k,n}(0)^{-1}\rho^{1-n/2}J_{k+n/2-1}(\rho),
\]
and, for \(\rho\ge1\),
\[
 |\tau_k^{(n)}(\rho)|
 \le C_n k^{n/2}\int_\rho^\infty s^{-n/2}\,ds
 =\frac{C_n k^{n/2}}{n/2-1}\rho^{1-n/2}.
\]
The last denominator is positive also in the lowest dimension \(n=3\).
For fixed \(\delta>0\), the bounds and \eqref{hn-fixed-angle-summability}
give locally uniform convergence on \(0<\rho<\infty\) of the series for
\(a\) and of its termwise logarithmic derivative. In particular,
\(r_\delta^{(n)}\) is locally \(\mathscr{C}^1\). Summation gives
\[
 |\mathcal D a(\rho,\cos\delta)|+|a(\rho,\cos\delta)-1|
 \le C_\delta\rho^D\quad(0<\rho\le1),
\]
and
\[
 |\mathcal D a(\rho,\cos\delta)|+|a(\rho,\cos\delta)|
 \le C_\delta\rho^{1-n/2}\quad(\rho\ge1).
\]
Here and below \(a=a_{n,D,\alpha}\).  The Bessel power series and
\eqref{hn-A-profile} similarly give
\[
 |A(u)-1|+|uA'(u)|\le Cu^\alpha\quad(0<u\le1),
\]
and the elementary bound \(|J_\nu|\le C\) gives
\[
 |A(u)|+|uA'(u)|\le Cu^{-(D+d/2-\alpha-1)}\quad(u\ge1),
\]
where \(A=A_{n,D,\alpha}\).  Since \(\delta>0\) is fixed,
\begin{equation}\label{hn-remainder-fixed-angle-endpoints}
 |r_\delta^{(n)}(\rho)|+|\mathcal D r_\delta^{(n)}(\rho)|
 \le C_\delta
 \begin{cases}
 \rho^\alpha,&0<\rho\le1,\\
 \rho^{-(n/2-1)},&\rho\ge1.
 \end{cases}
\end{equation}
In particular, both functions belong to
\(L^1(d\rho/\rho)\cap L^2(d\rho/\rho)\), and the remainder vanishes
at both logarithmic endpoints.

Moreover, \eqref{hn-tau-zero-elementary}--\eqref{hn-tau-infinity-elementary}
imply
\[
 \sum_{\ell\ge0}|c_\ell(\delta)|
 \int_0^\infty|\mathcal D\tau_{k_\ell}^{(n)}(\rho)|
 \frac{d\rho}{\rho}\le C_n S_\delta<\infty.
\]
Thus Fubini's theorem justifies termwise Mellin transformation on the
imaginary axis. The Bessel Mellin formula \cite[(10.22.43)]{DLMF} yields
\[
 \mathcal M[\mathcal D\tau_{k_\ell}^{(n)}](z)
 =-2^z\mathfrak b_\ell^{(n)}(z),\qquad
 \mathcal M[\mathcal D A(\rho\sin\delta)](z)
 =(\sin\delta)^{-z}\mathcal H_{D,\alpha}^{(n)}(z),
 \quad z=i\sigma.
\]
Consequently,
\[
 \mathcal M[\mathcal D r_\delta^{(n)}](i\sigma)
 =\mathcal E_{D,\alpha}^{(n)}(i\sigma,\delta),
 \qquad
 \mathcal M[\mathcal D r_\delta^{(n)}](i\sigma)
 =-i\sigma\mathcal M[r_\delta^{(n)}](i\sigma).
\]
The second identity is ordinary integration by parts, justified by
\eqref{hn-remainder-fixed-angle-endpoints}.  Plancherel on
\(v=\log\rho\) now gives
\begin{equation}\label{hn-Mellin-Plancherel}
 \int_0^\infty
 \left(|r_\delta^{(n)}(\rho)|^2+
 |\mathcal D r_\delta^{(n)}(\rho)|^2\right)
 \frac{d\rho}{\rho}
 =
 \frac1{2\pi}\int_{\mathbb R}
 (1+\sigma^{-2})
 |\mathcal E_{D,\alpha}^{(n)}(i\sigma,\delta)|^2\,d\sigma.
\end{equation}
The integrand at \(\sigma=0\) is interpreted by the continuous
extension supplied by the preceding transform identity; changing its
value at that single point would not affect the integral.

\subsection{Cancellation at low frequencies}

\begin{proposition}
\label{hn-small-frequency}
For \(|\sigma|\le1\),
\begin{equation}\label{hn-small-bound}
 \sup_{0<\delta\le\pi/2}
 |\mathcal E_{D,\alpha}^{(n)}(i\sigma,\delta)|
 \le C_{n,D,\alpha}|\sigma|.
\end{equation}
\end{proposition}

\begin{proof}
Write
\[
 h(z)=-2^{-z}\mathcal H_{D,\alpha}^{(n)}(z)
 =\frac{\Gamma((\alpha+z)/2)}{\Gamma(\alpha/2)}
 \frac{\Gamma(D+d/2-\alpha/2)}
      {\Gamma(D+d/2-(\alpha+z)/2)}.
\]
The constants in \eqref{hn-complex-constant} satisfy the exact identity
\[
 h(z)c_{D,n}(\alpha+z)=c_{D,n}(\alpha),
\]
because \(D+d/2=\lambda+1/2\).  Define
\begin{align} \label{hn-Fell}
 \mathfrak F_{\ell}^{(n)}(z)
 &=\frac{\Gamma(\ell+\alpha/2)}{\Gamma(\ell+(\alpha+z)/2)}
   \frac{\Gamma(\ell+D+n/2-(\alpha+z)/2)}{\Gamma(\ell+D+n/2-\alpha/2)}
\\ \notag
 &\quad\times
   \frac{\Gamma(\ell+D/2+z/2)}{\Gamma(\ell+D/2)}
   \frac{\Gamma(\ell+(D+n)/2)}{\Gamma(\ell+(D+n-z)/2)}.
\end{align}
The preceding identity for \(c_{D,n}\) gives
\[
 a_{2\ell}^{(n)}(\alpha)\mathfrak b_\ell^{(n)}(z)
 =h(z)a_{2\ell}^{(n)}(\alpha+z)\mathfrak F_\ell^{(n)}(z).
\]
Consequently, the complex Gegenbauer reconstruction gives exactly
\begin{equation}\label{hn-E-exact-cancellation}
 \mathcal E_{D,\alpha}^{(n)}(z,\delta)
 =2^z(\sin\delta)^\alpha h(z)
 \sum_{\ell\ge0}a_{2\ell}^{(n)}(\alpha+z)
       (1-\mathfrak F_\ell^{(n)}(z))
       C_{2\ell}^{\lambda}(\cos\delta).
\end{equation}
For fixed \(\delta>0\), all series in this calculation converge
absolutely for \(z=i\sigma\), \(|\sigma|\le1\): before cancellation
their terms are \(O_\delta((1+\ell)^{\alpha-\lambda-1})\), and
\(\lambda>\alpha\).  Thus the identity does not require Poisson
regularization.

Set
\[
 A_z=\alpha/2+z/2,\quad B_z=D+n/2-\alpha/2-z/2,
 \quad C_z=D/2+z/2,\quad E_z=(D+n)/2-z/2.
\]
Direct logarithmic differentiation gives
\begin{equation}\label{hn-log-F-derivative}
 \partial_z\log\mathfrak F_\ell^{(n)}(z)
 =\tfrac12\{-\psi(\ell+A_z)-\psi(\ell+B_z)
             +\psi(\ell+C_z)+\psi(\ell+E_z)\}.
\end{equation}
Uniformly on this compact parameter set,
\[
 \psi(\ell+a)=\log(1+\ell)
 +\frac{a-3/2}{1+\ell}+O((1+\ell)^{-2}).
\]
For \(\ell\ge1\), this follows by rewriting the usual expansion \cite[(5.11.2)]{DLMF} in
powers of \(1+\ell\); the bounded \(\ell=0\) remainder follows by
compactness, since all the Gamma arguments have positive real part.
Both leading orders cancel because
\begin{equation}\label{hn-balance}
 C_z+E_z=A_z+B_z=D+n/2.
\end{equation}
Since \(\mathfrak F_\ell^{(n)}(0)=1\), integrating along the segment
from zero to \(z=i\sigma\) yields
\begin{equation}\label{hn-Fell-bound}
 |1-\mathfrak F_\ell^{(n)}(z)|
 \le C|z|(1+\ell)^{-2}.
\end{equation}
The complex coefficient formula and boundedness of \(h(z)\) now give
\[
 |h(z)a_{2\ell}^{(n)}(\alpha+z)
 (1-\mathfrak F_\ell^{(n)}(z))|
 \le C|z|(1+\ell)^{\alpha-2D-n}.
\]
Moreover, \eqref{hn-Gegenbauer-global-bound} implies directly
\begin{equation}\label{hn-weighted-Gegenbauer}
 \sup_{0<\delta\le\pi/2}
 (\sin\delta)^\alpha|C_{2\ell}^{\lambda}(\cos\delta)|
 \le C(1+\ell)^{2D+n-3-\alpha}.
\end{equation}
Indeed, after setting \(v=(1+\ell)\delta\), the remaining factor is
bounded by \(Cv^\alpha(1+v)^{-\lambda}\).
Each summand in \eqref{hn-E-exact-cancellation} is therefore bounded
by \(C|z|(1+\ell)^{-3}\), uniformly in \(\delta\).  Summation proves
\eqref{hn-small-bound}.
\end{proof}

\subsection{Factorization via the generalized sine transform}

For the rest of this section \(du=\sigma_d^{-1}d\sigma(u)\) denotes normalized
spherical measure, where \(\sigma_d=|\mathbb S^d|\).
We work on the space of even, mean-zero distributions on \(\mathbb S^d\).
This convention removes the constant mode: Rubin's transform has a pole
there when \(z=0\), whereas its restriction to positive harmonic degrees
is regular.  Define
\begin{equation}\label{hn-Bz}
 \mathcal B_z^{(n)}=\sum_{\substack{k\ge2\\ k\ {\rm even}}}
 b_k^{(n)}(z)\Pi_k,\qquad
 b_k^{(n)}(z)=
 \frac{\Gamma((k+z)/2)}{\Gamma(k/2)}
 \frac{\Gamma((k+n)/2)}{\Gamma((k+n-z)/2)}.
\end{equation}
Rubin's normalized generalized sine transform on \(\mathbb S^d\) has
kernel \(c_{d,\eta}(\sin d(\theta,u))^{\eta-d}\) and even multiplier
\begin{equation}\label{hn-Q-multiplier}
 q_\eta(k)=
 \frac{\Gamma((k+d-\eta)/2)\Gamma((k+1)/2)}
 {\Gamma((k+\eta+1)/2)\Gamma((k+d)/2)};
\end{equation}
see \cite[(3.16)--(3.17)]{Rubin}.  Let \(P_d\) be the critical conformal
Laplacian on the round sphere, with spectrum
\begin{equation}\label{hn-Pd-spectrum}
 P_d\Pi_k=\frac{\Gamma(k+d)}{\Gamma(k)}\Pi_k\quad(k\ge1),
 \qquad P_d1=0.
\end{equation}
Only the displayed spectrum will be used. In particular, if
\(\mathcal N\Pi_k=k\Pi_k\) on all degrees, then
\[
 P_d=\prod_{l=0}^{d-1}(\mathcal N+l).
\]
This polynomial identity will let us handle odd and even \(d\)
without invoking a local formula for a fractional differential operator.

\begin{proposition}
\label{hn-Bz-factorization}
For \(d\ge2\), \(n=d+1\), on even mean-zero distributions,
\begin{equation}\label{hn-critical-factorization}
 \boxed{\mathcal B_z^{(n)}=2^{-d}P_dQ^{d-z}.}
\end{equation}
The identity is meromorphic in \(z\), and is regular at \(z=0\) on this
space, where both sides equal the identity.
\end{proposition}
\begin{proof}
For every positive even \(k\), duplication gives
\[
 2^{-d}\frac{\Gamma(k+d)}{\Gamma(k)}=
 \frac{\Gamma((k+d)/2)\Gamma((k+d+1)/2)}
 {\Gamma(k/2)\Gamma((k+1)/2)}.
\]
Multiplying by \(q_{d-z}(k)\) cancels the intermediate factors and
leaves \(b_k^{(n)}(z)\).  Equality on each harmonic space proves the
assertion.  All harmonics in the model have degree at least \(D>0\),
so no constant mode arises in its application.
\end{proof}

For example, \(2^{-2}P_2=\tfrac14(-\Delta_{\mathbb S^2})\), while
\(2^{-3}P_3=\tfrac18(-\Delta_{\mathbb S^3})
\sqrt{-\Delta_{\mathbb S^3}+1}\).

\subsection{Rotations and cancellation at the poles}
\begin{lemma}
\label{hn-conormal-stationary-phase}
Let \(d=n-1\ge2\), \(0<\alpha<1\) and let \(D\) satisfy
\eqref{hn-D-choice}. Set \(\beta=D-\alpha\), and write
\[
 F(u)=P_D(u')|u'|^{-\alpha},\qquad
 g=2^{-d}P_dF,\qquad u=(u',u_n)\in\mathbb S^d .
\]
Set \(F=0\) at the two poles. If \(W:[-1,1]\to\mathbb C\) is
bounded and measurable, then for
\(\theta=(\sin\delta\,\omega,\cos\delta)\), \(0\le\delta\le\pi/2\),
\begin{equation}\label{hn-stationary-bound}
 \left|\int_{\mathbb S^d} W(\theta\cdot u)g(u)\,du\right|
 \le C_{n,D,\alpha}\|W\|_{L^\infty([-1,1])}(\sin\delta)^\beta .
\end{equation}
\end{lemma}

\begin{proof}
The cancellation comes from the transverse harmonic. We rotate the
input to keep the zonal kernel fixed. Since the latter will not be
differentiated, no uniform differentiability with respect to a Mellin
parameter is needed.

\smallskip
\noindent\emph{Dyadic pieces and the cost of \(P_d\).}
Use a smooth partition in \(|u'|\) to write \(F=\sum_R F_R\).
The small scales \(R=2^{-l}\) are supported on
\(R/2\le |u'|\le2R\) at the two poles. We choose the cutoffs by
dilating a fixed smooth bump and include the part away from both
poles as one term \(R=1\). Write \(X\) for the generator of rotations
in the plane spanned by \((\omega,0)\) and the north pole \(e_n\).
In either polar chart \(u'=y\) the small pieces are
\(R^\beta\) times a fixed smooth function of \(y/R\) supported in
a fixed annulus. Thus for \(j=0,\ldots,D\), uniformly in the direction,
\begin{equation}\label{hn-piece-sobolev}
 \|X^j F_R\|_{L^1(\mathbb S^d)}\le C R^{\beta-j+d},\qquad
 \|X^j F_R\|_{H^d(\mathbb S^d)}\le C R^{\beta-j-d/2}.
\end{equation}
Indeed, each of at most \(j+d\) derivatives costs \(R^{-1}\) and
the supporting caps have measure \(O(R^d)\). The same bounds hold
for the smooth piece at \(R=1\). As \(\beta>d\), the series converges
in \(H^d\). The spectral formula \eqref{hn-Pd-spectrum} gives
\[
 \|P_d h\|_{L^2(\mathbb S^d)}\le C_d\|h\|_{H^d},
 \qquad P_dX^j h=X^jP_d h\quad(h\in \mathscr{C}^\infty),
\]
since \(P_d\) commutes with rotations. In particular
\(g=\sum_R g_R\) in \(L^2\), where \(g_R=2^{-d}P_d F_R\).

We claim the sharper bound
\begin{equation}\label{hn-piece-L1}
 \|X^j g_R\|_{L^1(\mathbb S^d)}\le C R^{\beta-j},\qquad 0\le j\le D.
\end{equation}
For small \(R\), let \(E_R\) be the union of the caps \(|u'|\le4R\).
On \(E_R\) the \(L^1\) norm is bounded by
\[
 C |E_R|^{1/2}\|X^j F_R\|_{H^d}
 \le C R^{d/2} R^{\beta-j-d/2}.
\]
For the finitely many larger scales the global \(L^2\) bound suffices.
For the complement we give an off-support estimate, needed because
\(P_d\) need not be local.

The Poisson kernel for normalized measure on \(\mathbb S^d\) is
\[
 \mathcal P_s(u,w)=\frac{1-s^2}{[(1-s)^2+s|u-w|^2]^{(d+1)/2}},
 \qquad 0<s<1 .
\]
It acts on degree \(k\) by \(s^k\), by the Poisson formula applied to
a solid harmonic \cite[Chapter~5]{ABR}. Thus the kernel of
\(s^{\mathcal N}P_d\) is
\(\prod_{l=0}^{d-1}(s\partial_s+l)\mathcal P_s\).
Put \(H=(1-s)^2+s|u-w|^2\). For \(1/2\le s<1\),
\[
 |H'|\le C\sqrt H,\qquad H''=2,\qquad |1-s^2|\le2\sqrt H .
\]
Since the higher derivatives of \(H\) vanish, the product and chain
rules give
\[
 |\partial_s^m\mathcal P_s(u,w)|
 \le C_m H^{-(d+m)/2}\le C_d|u-w|^{-2d},
 \qquad 0\le m\le d,\quad u\ne w.
\]
Indeed a derivative of \(H^{-a}\) costs at most \(H^{-1/2}\)
relative to its previous bound, and differentiating \(1-s^2\)
once or twice satisfies the same count. Now \(s^{\mathcal N}P_dh\)
converges to \(P_dh\) in \(L^2\) for smooth \(h\). Off its support
the kernels converge under the integral on every compact subset.
We obtain, there,
\[
 |P_dh(u)|\le C_d\int |u-w|^{-2d}|h(w)|\,dw .
\]
For \(w\in\supp F_R\) and \(u\notin E_R\) we have \(|u-w|\ge2R\).
Using the cap volume bound \(|B(w,t)\cap\mathbb S^d|\le C_dt^d\)
and summing over dyadic distances gives
\[
 \sup_{w\in\supp F_R}\int_{E_R^c}|u-w|^{-2d}du
 \le C_d\sum_{l\ge0}(2^lR)^{-d}\le C_d'R^{-d}.
\]
Consequently the \(L^1(E_R^c)\) norm of \(X^jg_R\) is at most
\(C R^{-d}\|X^jF_R\|_{L^1(\mathbb S^d)}\le C R^{\beta-j}\).
This proves \eqref{hn-piece-L1} for both parities of \(d\).

\smallskip
\noindent\emph{Vanishing of the lower rotation derivatives.}
Let \(S_t\) be the above rotation, with \(S_\delta e_n=\theta\)
and \(\partial_t h(S_tu)=(Xh)(S_tu)\). In ambient coordinates,
\[
 X=u_n\partial_\omega-(u'\cdot\omega)\partial_{u_n},
 \qquad \partial_\omega=\omega\cdot\nabla_{u'} .
\]
Let \(\mathcal Z\) be averaging over the orthogonal group acting on
\(u'\) and fixing \(u_n\). For a smooth function \(b(u_n)\),
integration by parts for the rotation gives
\[
 \int b(u_n)X^jF_R(u)\,du=(-1)^j\int F_R(u)X^jb(u_n)\,du=0
 \quad(0\le j<D).
\]
Indeed, \(Xu_n=-u'\cdot\omega\) and \(X(u'\cdot\omega)=u_n\).
By induction \(X^jb\) is a polynomial of degree at most \(j\) in
\(u'\cdot\omega\), with coefficients depending only on \(u_n\).
On each latitude \(F_R\) is a scalar multiple of \(Y_D\), which is
orthogonal to all restrictions of polynomials of degree less than \(D\).
Thus \(\mathcal Z X^jF_R=0\). Since \(P_d\) commutes with \(\mathcal Z\)
and with \(X\), the same is true of \(g_R\):
\begin{equation}\label{hn-low-Taylor-vanishing}
 \int W(u_n)X^j g_R(u)\,du=0\qquad(j<D).
\end{equation}
Only the smooth test function \(b\), never \(W\), has been differentiated.

\smallskip
\noindent\emph{Taylor's formula and summation.}
By rotation invariance the contribution of \(g_R\) is
\[
 I_R(\delta)=\int W(u_n)g_R(S_\delta u)\,du .
\]
Each \(g_R\) is smooth. The integral Taylor formula and
\eqref{hn-low-Taylor-vanishing} give
\[
 I_R(\delta)=\frac1{(D-1)!}\int_0^\delta
  (\delta-t)^{D-1}\int W(u_n)(X^Dg_R)(S_tu)\,du\,dt .
\]
Using \eqref{hn-piece-L1} with \(j=0,D\) gives the two bounds
\[
 |I_R(\delta)|\le C\|W\|_{L^\infty([-1,1])}
             \min\{R^\beta,\delta^D R^{\beta-D}\}.
\]
The sum converges absolutely. For \(0<\delta<1\), since
\(0<\beta<D\), it is bounded by
\[
 C\|W\|_{L^\infty([-1,1])}\left(\sum_{R\le\delta}R^\beta+
                 \delta^D\sum_{R>\delta}R^{-\alpha}\right)
 \le C'\|W\|_{L^\infty([-1,1])}\delta^\beta.
\]
At \(\delta=0\) use \eqref{hn-low-Taylor-vanishing} with \(j=0\);
for \(1\le\delta\le\pi/2\) use \(\|g\|_{L^1(\mathbb S^d)}<\infty\).
As \(\sin\delta\asymp\delta\) on the stated interval, this proves
\eqref{hn-stationary-bound}.
\end{proof}

\subsection{Proof of Proposition~\ref{prop:F}}
\begin{proposition}
\label{hn-global-Mellin}
For all \(\sigma\in\mathbb R\) and
\(0<\delta\le\pi/2\),
\begin{equation}\label{hn-global-E-bound}
 |\mathcal E_{D,\alpha}^{(n)}(i\sigma,\delta)|
 \lesssim_{n,D,\alpha}
 \frac{|\sigma|}{(1+|\sigma|)^{1+d/2}}.
\end{equation}
Consequently,
\begin{equation}\label{hn-uniform-square}
 \sup_{0<\delta\le\pi/2}
 \int_0^\infty
 \left(|r_\delta^{(n)}(\rho)|^2+
 |\mathcal D r_\delta^{(n)}(\rho)|^2\right)
 \frac{d\rho}{\rho}<\infty.
\end{equation}
\end{proposition}

\begin{proof}
Choose \(\omega_0=e_1\), so that \(Y_D(\omega_0)=1\), and put
\(\theta_\delta=(\sin\delta\,\omega_0,\cos\delta)\).  For \(z=i\sigma\), \(\sigma\ne0\),
the harmonic expansion of \(F\) and \eqref{hn-critical-factorization}
give the exact scalar identity
\begin{equation}\label{hn-G-as-sine-transform}
 \mathcal G_{D,\alpha}^{(n)}(z,\delta)
 =-2^z(\sin\delta)^{-\beta}
   [Q^{d-z}g](\theta_\delta).
\end{equation}
To justify pointwise evaluation, first use finite harmonic sums
\(F_N\). On degree \(D+2\ell\), \(b_{D+2\ell}^{(n)}(z)\)
equals \(\mathfrak b_\ell^{(n)}(z)\), and
\((\sin\delta)^{D-\beta}=(\sin\delta)^\alpha\).
By \eqref{hn-m-Sobolev}, \(F_N\to F\) in \(H^d\), so
\(2^{-d}P_dF_N\to g\) in \(L^2\), hence in \(L^1\).
For fixed \(\sigma\ne0\) the sine kernel is bounded; its integrals
therefore converge uniformly in the center. The scalar series in
\eqref{hn-G} converges absolutely for each \(\delta>0\) under
consideration, by \eqref{hn-fixed-angle-summability} and the boundedness
in \(\ell\) of \(\mathfrak b_\ell^{(n)}(i\sigma)\) for fixed \(\sigma\)
by Stirling's formula. This gives \eqref{hn-G-as-sine-transform}.
Thus no division by \(Y_D\) on its zero set is involved.  With normalized
spherical measure, Rubin's sine transform has kernel constant
\[
 c_{d,d-i\sigma}
 =\frac{\sigma_d}{2\pi^{d/2}}
 \frac{\Gamma(i\sigma/2)}
      {\Gamma((d-i\sigma)/2)},
\]
where \(\sigma_d=2\pi^{(d+1)/2}/\Gamma((d+1)/2)\) is the area of
\(\mathbb S^d\); see \cite[(3.16)]{Rubin}.  Its modulus is
\(O(|\sigma|^{-d/2})\) by Stirling's formula.
Apply Lemma~\ref{hn-conormal-stationary-phase} with
\(W(s)=(1-s^2)^{-i\sigma/2}\) for \(|s|<1\), setting \(W(\pm1)=0\).
It has norm one. Hence, for \(|\sigma|\ge1\),
\begin{equation}\label{hn-G-large}
 |\mathcal G_{D,\alpha}^{(n)}(i\sigma,\delta)|
 \le C |\sigma|^{-d/2}(\sin\delta)^{-\beta}(\sin\delta)^\beta
 = C|\sigma|^{-d/2}.
\end{equation}
Directly from \eqref{hn-H},
\begin{equation}\label{hn-H-large}
 |\mathcal H_{D,\alpha}^{(n)}(i\sigma)|
 \lesssim_{n,D,\alpha}
 |\sigma|^{\alpha-D-d/2}
 =|\sigma|^{-\beta-d/2}.
\end{equation}
Thus \(\mathcal E\) is \(O(|\sigma|^{-d/2})\) for
\(\sigma\ge1\); the same estimate for \(\sigma\le-1\) follows by complex
conjugation, since all underlying spherical data are real.
Proposition~\ref{hn-small-frequency} supplies the
\(O(|\sigma|)\) bound at the origin, proving
\eqref{hn-global-E-bound}.  Since
\[
 (1+\sigma^{-2})
 \left(\frac{|\sigma|}
 {(1+|\sigma|)^{1+d/2}}\right)^2
 \in L^1(\mathbb R),
\]
\eqref{hn-Mellin-Plancherel} proves \eqref{hn-uniform-square}.
\end{proof}

Since \(\mathcal E_{D,\alpha}^{(n)}(i\sigma,\delta)\) is the Mellin
transform of \(\mathcal D r_\delta^{(n)}\), the two estimates in
Proposition~\ref{hn-global-Mellin} prove Proposition~\ref{prop:F}.

\medskip
\noindent{\bf Acknowledgements. } The authors acknowledge the use of AI assistance in checking the correctness of some arguments.

\end{document}